\documentclass[a4paper,12pt]{amsart}

\usepackage{float}
\usepackage{euscript,verbatim}
\usepackage{graphicx}
\usepackage[usenames]{color}
\usepackage[colorlinks,linkcolor=red,anchorcolor=blue,citecolor=blue]{hyperref}
\usepackage{amsmath}
\usepackage{amsthm}
\usepackage{graphicx} 
\usepackage{amssymb} 
\usepackage{amsfonts}

\usepackage{mathrsfs}
\usepackage{amscd}

\usepackage{tikz-cd}
\usetikzlibrary{arrows.meta,patterns}

\usepackage{bbm}

\usepackage{booktabs,tabularx}

\makeatletter
\newcommand{\svdots}{%
  \vbox{\fontsize{\sf@size}{\sf@size pt}\linespread{0.3}\selectfont
    \kern0.2\baselineskip
    \hbox{.}\hbox{.}\hbox{.}%
    \kern0.1\baselineskip
  }%
}
\makeatother

\theoremstyle{plain}
\newtheorem{main theorem}{Main Theorem}
\newtheorem{theorem}{Theorem}[section]
\newtheorem{lemma}[theorem]{Lemma}
\newtheorem*{quotedtheorem}{Theorem}
\newtheorem*{quotedlemma}{Lemma}

\newtheorem{proposition}[theorem]{Proposition}

\newtheorem{lemma-definition}[theorem]{Lemma-Definition}
\theoremstyle{definition}
\newtheorem{definition}[theorem]{Definition}
\newtheorem{remark}[theorem]{Remark}
\newtheorem{example}[theorem]{Example}

\makeatletter 
\@addtoreset{equation}{section}
\numberwithin{equation}{section}

\DeclareMathOperator{\diam}{diam}

\newcommand{\h}{h_{\mathrm{top}}}

\title{Intervals in the Lagrange and Markov Spectra}
\author{Koki Yamada}
\address{Department of Mathematics, Graduate School of Science,
Kyoto University, Kyoto 606-8502, Japan}
\email{yamada.koki.65d@st.kyoto-u.ac.jp}

\begin{document}

\begin{abstract}
We prove that the Lagrange spectrum $L$ and the Markov spectrum $M$
have nonempty interior below Hall's ray. More precisely, we show that
\[
  [4.51104888,\,4.52]\cup[4.52173315,\,4.52762938]\subseteq L\cap M.
\]
These two intervals lie in distinct connected components of each
spectrum. We also give a computer-assisted proof of Freiman's result
that
\[
  [c_{\mathrm F},\infty)\subseteq L\cap M,
\]
where $c_{\mathrm F}=4.527829566\ldots$ is Freiman's constant.

Both proofs are inspired by a covering argument of Schecker.
We use a computer to search for admissibility conditions and to verify
that every admissible interval is covered by finitely many admissible
successors.
\end{abstract}

\maketitle

\section{Introduction}

\subsection{Background}\label{sec:background}

Let $\alpha$ be an irrational number. By Dirichlet's theorem, the
inequality
\[
  \left|\alpha-\frac{p}{q}\right|<\frac{1}{cq^2}
\]
has infinitely many solutions $(p,q)\in\mathbb Z\times\mathbb N$
when $c=1$. Hurwitz proved that $\sqrt{5}$ is the largest value of
$c$ for which this holds for every irrational $\alpha$.

For a fixed $\alpha$, the supremum of the constants $c>0$ for which
this inequality has infinitely many solutions is called the
\emph{Lagrange value} of $\alpha$. It is given by
\[
  \ell(\alpha)=\limsup_{q\to\infty}\max_{p\in\mathbb Z}
  \frac{1}{q^2\left|\alpha-p/q\right|}.
\]
The \emph{Lagrange spectrum} is the set
\[
  L=\{\ell(\alpha):\alpha\in\mathbb R\setminus\mathbb Q,\;
      \ell(\alpha)<\infty\}.
\]
In particular, $\min L=\ell((1+\sqrt{5})/2)=\sqrt{5}$.

The \emph{Markov spectrum} $M$ is defined in terms of indefinite
binary quadratic forms. For a real form $Q(x,y)=ax^2+bxy+cy^2$
of discriminant $b^2-4ac=1$, put
\[
  m(Q)=\inf_{(p,q)\in\mathbb Z^2\setminus\{(0,0)\}}|Q(p,q)|.
\]
Then $M$ consists of the reciprocals $1/m(Q)$ for all such forms
with $m(Q)>0$.

Perron gave a common description of the two spectra in terms of
continued fractions.
Let $\Sigma=\mathbb N^{\mathbb Z}$. For $z=(z_i)_{i\in\mathbb Z}\in\Sigma$,
put
\begin{equation}\label{eq:perron}
  \lambda_i(z)=z_i+[0;z_{i-1},z_{i-2},\ldots]
                   +[0;z_{i+1},z_{i+2},\ldots].
\end{equation}
Then
\[
  \begin{aligned}
    L&=\left\{\limsup_{i\to+\infty}\lambda_i(z):
         z\in\Sigma,\;\limsup_{i\to+\infty}\lambda_i(z)<\infty\right\},\\
    M&=\left\{\sup_{i\in\mathbb Z}\lambda_i(z):
         z\in\Sigma,\;\sup_{i\in\mathbb Z}\lambda_i(z)<\infty\right\}.
  \end{aligned}
\]
Both spectra are closed and $L\subseteq M$.

Markov determined both spectra below $3$.
There they coincide and form a discrete set with $3$ as its only
accumulation point.

At the other end of the spectra, the situation is quite different.
In 1947 Hall~\cite{Hall} proved that $[6,\infty)\subseteq L$
by studying sums of continued fractions with bounded partial quotients.
For the Gauss--Cantor set
\[
  C_4=\{[0;a_1,a_2,\ldots]:a_j\in\{1,2,3,4\}\text{ for all }j\},
\]
Hall showed that
\[
  C_4+C_4=[\sqrt{2}-1,\,4(\sqrt{2}-1)].
\]
Since this interval has length greater than one, its consecutive
integer translates overlap. Thus for every $x\geq6$ there is an integer
$z_0$ such that $x-z_0\in C_4+C_4$. Since $x-z_0<2$, we have $z_0\geq5$.
By~\eqref{eq:perron}, we can therefore choose $z\in\Sigma$ such that
\[
  \lambda_0(z)=x,\qquad z_0\geq5,\qquad z_i\leq4\quad(i\ne0).
\]
For $i\ne0$ we have $\lambda_i(z)<z_i+2\leq6\leq x$.
Thus $\sup_{i\in\mathbb Z}\lambda_i(z)=x$, so $x\in M$.

Let $w$ be the sequence obtained by concatenating the blocks
$z_{-n}\cdots z_0\cdots z_n$ for $n=1,2,\ldots$ and extending the
result arbitrarily to the left. At the centers of these blocks,
$\lambda_i(w)$ tends to $x$. At all other positions in the blocks,
$w_i\leq4$, so the same estimate gives $\lambda_i(w)<6$.
Hence $\limsup_{i\to+\infty}\lambda_i(w)=x$, so $x\in L$.

Freiman and Yudin, and later Hall himself, extended the known
half-line in $L$ to the left.
Freiman and Schecker~\cite{Schecker} each obtained
$[\sqrt{21},\infty)\subseteq L$.\footnote{Schecker's 1977 paper is an
abridged version of his 1972 doctoral dissertation
(see~\cite[p.~141]{Schecker}).}
In 1975 Freiman determined the
optimal left endpoint for both spectra.

\begin{theorem}[Freiman~\cite{Freiman}]\label{thm:freiman}
Let
\[
  c_{\mathrm F}=\frac{2221564096+283748\sqrt{462}}{491993569}
  =4.527829566160879\ldots.
\]
\renewcommand{\theenumi}{\roman{enumi}}
\begin{enumerate}
\item\label{item:ray} $[c_{\mathrm F},\infty)\subseteq L\cap M$.
\item\label{item:freiman-gap} There exists $\varepsilon>0$ such that
  $M\cap(c_{\mathrm F}-\varepsilon,c_{\mathrm F})=\varnothing$.
\end{enumerate}
\end{theorem}

Thus $[c_{\mathrm F},\infty)$ is the largest half-line in each spectrum.
It is called \emph{Hall's ray}, and its left endpoint $c_{\mathrm F}$
is known as \emph{Freiman's constant}.

For the classical results described above, we refer the reader to
Cusick and Flahive~\cite{CF} and Lima et al.~\cite{LMMR}.

The results of Markov and Freiman give a complete description of
both spectra below $3$ and from $c_{\mathrm F}$ onwards, respectively.
Much less is known about their structure between these two values.
Matheus and Moreira~\cite{MM} proved that
$\dim_{\mathrm H}(M\setminus L)<1$. Since $L$ is closed, any point of
$\operatorname{int}M$ outside $L$ would lie in an open interval
contained in $M\setminus L$, contradicting the above dimension bound.
Thus $\operatorname{int}L=\operatorname{int}M$.

A natural question is how far to the left this common interior
extends. Using techniques from dynamical systems,
Moreira~\cite[Theorem~1]{Moreira} proved that the Hausdorff dimensions
of the two spectra below any threshold $t$ coincide,
\[
  \dim_{\mathrm H}\bigl(L\cap(-\infty,t)\bigr)
  =\dim_{\mathrm H}\bigl(M\cap(-\infty,t)\bigr),
\]
and that their common value $d(t)$ depends continuously on $t$.

The first $t$ for which $d(t)=1$ gives a lower bound for
$\inf\operatorname{int}L$. Write
\[
  t_1=\min\{t\in\mathbb R:d(t)=1\}.
\]
Moreira~\cite[p.~147]{Moreira} showed that $t_1<\sqrt{12}$.
More recently, Matheus, Moreira, Pollicott and Vytnova~\cite[Theorem~2.1]{MMPV}
proved that $t_1=3.334384\ldots$.
Although $L\cap(-\infty,t_1]$ has Hausdorff dimension one, it has
Lebesgue measure zero and hence empty interior.

Moreira~\cite[p.~149, Question~(3)]{Moreira} asked whether $L$ contains
intervals of positive length arbitrarily close to $t_1$ from the right,
or equivalently, whether
\[
  t_1=\inf\operatorname{int}L.
\]

In 1973, Berstein conjectured that $[4.1,4.52]\subseteq L$
(see Erazo, Matheus and Moreira~\cite[pp.~2--3]{EMM}).

Berstein's conjecture and a positive answer to Moreira's question
each imply that
\[
  \operatorname{int}\bigl(L\cap(-\infty,c_{\mathrm F}]\bigr)
  \neq\varnothing.
\]
Yet even this weaker statement was described as a wide-open problem
by Erazo, Jeffreys and Moreira~\cite[arXiv, p.~6]{EJM}.

\subsection{Main results}

In 2024, Zhang~\cite[p.~2]{Zhang} noted that Freiman's proof
involved over a hundred pages of computations and had yet to be
verified. The original aim of this research was to verify
Theorem~\ref{thm:freiman}.\footnote{In 2026, while this work was in
progress, AI agents collaborating on Prove2Me formalized both parts
of the theorem in Lean~4~\cite{Prove2Me}.}

For a short proof of Theorem~\ref{thm:freiman}~\textup{(\ref{item:freiman-gap})},
see Lima et al.~\cite[Appendix~D, pp.~183--187]{LMMR}.
Most of the work in Freiman's original proof concerns
part~\textup{(\ref{item:ray})}.

In this paper, we give a computer-assisted proof of
Theorem~\ref{thm:freiman}~\textup{(\ref{item:ray})}.

Our main result is the following theorem, obtained by applying the
same method below Hall's ray.

\begin{theorem}[Intervals below Hall's ray]\label{thm:below}
The intervals
\[
  I_1=[4.52173315,\,4.52762938],\qquad I_2=[4.51104888,\,4.52]
\]
satisfy $I_1\cup I_2\subseteq L\cap M$.
The decimal endpoints are exact.
\end{theorem}

In particular, both spectra have nonempty interior below Hall's ray.
The interval $I_1$ contains $[4.5249,4.525]$, which Erazo, Matheus
and Moreira~\cite[p.~5]{EMM} suggested might lie entirely in $L$.
The interval $I_2$ covers the rightmost part of Berstein's conjectured
interval $[4.1,4.52]$.

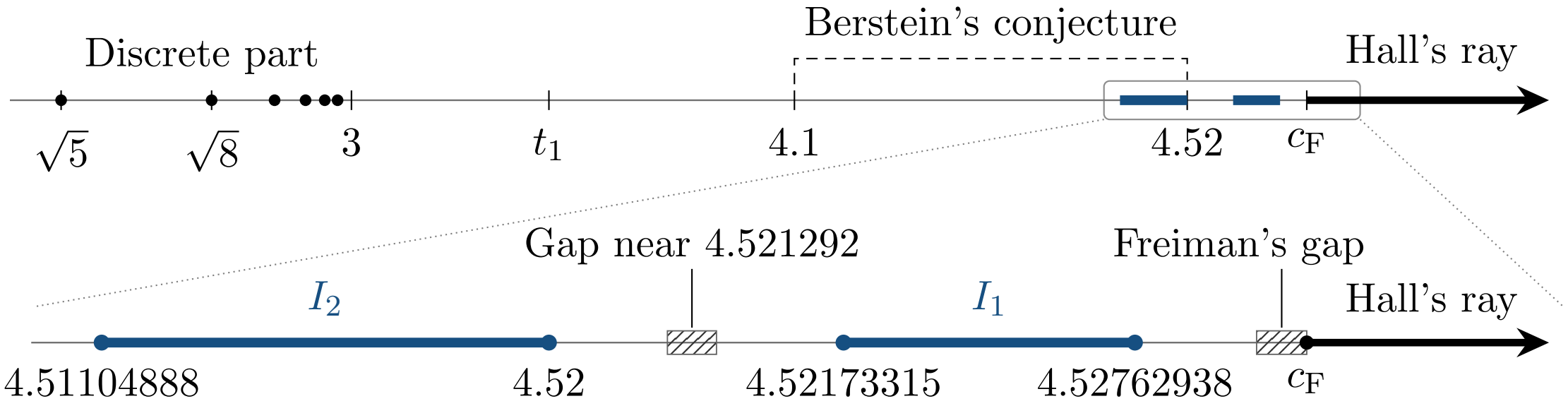
\begin{figure}[H]
\centering
\definecolor{intervalblue}{RGB}{22,79,129}
\begin{tikzpicture}[
    x=1cm,y=1cm,font=\small,
    axis/.style={draw=black!55,line width=.45pt},
    ray/.style={line width=2pt,-{Stealth[length=3mm,width=2.7mm]}},
    interval/.style={line width=2.6pt,intervalblue},
    gap/.style={pattern=north east lines,pattern color=black!80,
                draw=black!60,line width=.35pt}]
  \draw[black!50,densely dotted]
    (10.25,-.18)--(.25,-1.93) (12.65,-.18)--(14.55,-1.93);
  \draw[black!45,rounded corners=1.5pt] (10.25,-.18) rectangle (12.65,.18);
  \draw[axis] (0,0)--(14.35,0);
  \foreach \x in {.48,1.89,2.48,2.77,2.95,3.07}
    \fill (\x,0) circle (1.55pt);
  \node[above] at (1.8,.1) {Discrete part};
  \foreach \x/\lab in {.48/\sqrt{5},1.89/\sqrt{8},3.2/3,5.05/t_1,
                       7.35/4.1,11.03/4.52,12.15/c_{\mathrm F}}{
    \draw (\x,-.092)--(\x,.092);
    \node[below,fill=white,inner sep=1.5pt] at (\x,-.21) {$\lab$};
  }
  \draw[densely dashed] (7.35,.15)--(7.35,.39)
    --node[above] {Berstein's conjecture} (11.03,.39)--(11.03,.19);
  \draw[interval] (10.4,0)--(11.03,0) (11.46,0)--(11.9,0);
  \draw[ray] (12.15,0)--(14.42,0);
  \node[above] at (13.32,.13) {Hall's ray};
  \begin{scope}[shift={(0,-2.27)}]
    \draw[axis] (.2,0)--(14.35,0);
    \foreach \a/\b/\lab in {.86/5.05/I_2,7.81/10.54/I_1}{
      \draw[interval] (\a,0)--node[above=2pt] {$\lab$} (\b,0);
      \foreach \x in {\a,\b} \fill[intervalblue] (\x,0) circle (2.12pt);
    }
    \draw[ray] (12.15,0)--(14.42,0);
    \node[above=2pt] at (13.32,0) {Hall's ray};
    \foreach \x/\lab in {.86/4.51104888,5.05/4.52,7.81/4.52173315,
                         10.54/4.52762938,12.15/c_{\mathrm F}}
      \node[below=3pt] at (\x,0) {$\lab$};
    \draw[gap] (6.16,-.11) rectangle (6.62,.11);
    \draw[gap] (11.68,-.11) rectangle (12.15,.11);
    \fill (12.15,0) circle (1.9pt);
    \draw[thin] (6.39,.14)--(6.39,.69)
      node[above,fill=white,inner sep=1pt] {Gap near $4.521292$};
    \draw[thin] (11.915,.14)--(11.915,.69)
      node[above,fill=white,inner sep=1pt,xshift=-4mm] {Freiman's gap};
  \end{scope}
\end{tikzpicture}
\par\smallskip
\caption{A schematic view of the Lagrange and Markov spectra.
The blue segments indicate the intervals of Theorem~\ref{thm:below},
and the hatched regions indicate known gaps in both spectra.
The figure is not to scale.}
\label{fig:spectra}
\end{figure}

The two intervals lie in distinct connected components of each
spectrum. Indeed, Erazo, Matheus and Moreira~\cite[Proposition~4.1]{EMM}
proved that $M$ has a gap near $4.521292$, between $I_2$ and $I_1$
(see Figure~\ref{fig:spectra}).
We do not determine the full extent of either component.

\subsection{Outline of the proof}

Given two finite words $a,b$ over $\{1,2,3,4\}$, consider the set of sums
\[
  \bigl\{[0;au]+[0;bv]:u,v\in\{1,2,3\}^{\mathbb N}\bigr\}.
\]
Schecker~\cite[Definition~1]{Schecker} selects a subinterval
$I(a\mid b)$ of the convex hull of this set and calls it a
\emph{T-interval}. His aim is to show that, under suitable conditions,
every point of $I(a\mid b)$ can be represented as such a sum.

Extending one or both words with digits from
$\{1,2,3\}$ gives a \emph{$3$-successor} of $I(a\mid b)$. The key
to his argument is the following property of the T-intervals he
calls \emph{admissible}.

\begin{quotedlemma}[Schecker~{\cite[Lemma~1]{Schecker}}]
Every admissible T-interval is covered by its admissible $3$-successors.
\end{quotedlemma}

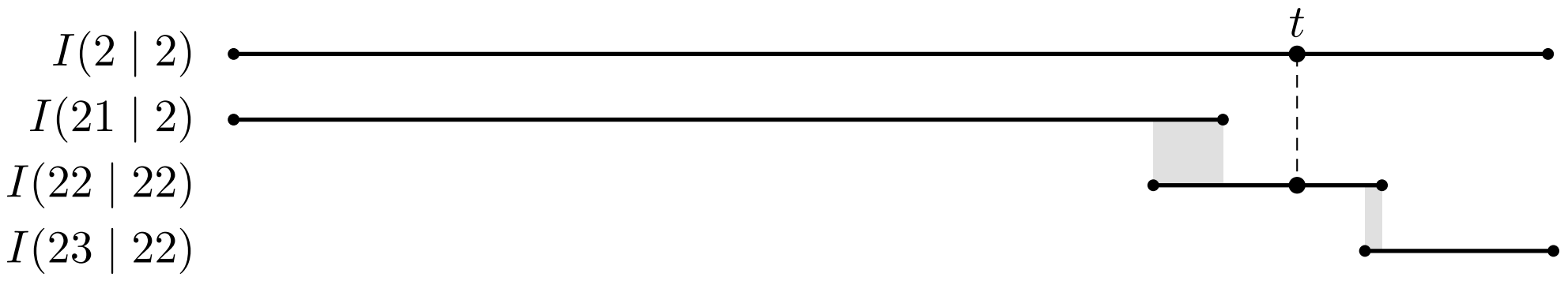
\begin{figure}[H]
\centering
\begin{tikzpicture}[x=1cm,y=0.55cm,font=\small]
  \fill[black!12] (7.696497,-1) rectangle (8.279280,-2);
  \fill[black!12] (9.467917,-2) rectangle (9.610327,-3);
  \foreach \a/\b/\lo/\hi [count=\i from 0] in
      {2/2/0/11,21/2/0/8.279280,22/22/7.696497/9.610327,
       23/22/9.467917/11.045278}{
    \node[left=5pt] at (0,-\i) {$I(\a\mid\b)$};
    \draw[line width=1pt] (\lo,-\i) -- (\hi,-\i);
    \foreach \x in {\lo,\hi} \fill (\x,-\i) circle (1.4pt);
  }
  \draw[densely dashed] (8.9,0) node[above] {$t$} -- (8.9,-2);
  \foreach \y in {0,-2} \fill (8.9,\y) circle (2pt);
\end{tikzpicture}
\caption{Three admissible $3$-successors cover $I(2\mid2)$.
For the point $t$ shown, we continue with $I(22\mid22)$.}
\label{fig:schecker-cover}
\end{figure}

Fix a point $t$ in an admissible T-interval $I(a\mid b)$ and
choose an admissible $3$-successor
containing $t$, as in Figure~\ref{fig:schecker-cover}. Since the
successor is itself admissible, we can repeat this step indefinitely.
Admissibility ensures that both words grow arbitrarily long.
Passing to the limit gives the following result.

\begin{quotedtheorem}[Schecker~{\cite[Satz~1]{Schecker}}]
If $I(a\mid b)$ is admissible, then for every $t\in I(a\mid b)$
there exist $u,v\in\{1,2,3\}^{\mathbb N}$ such that
\[
  t=[0;au]+[0;bv].
\]
\end{quotedtheorem}

Schecker~\cite[Lemma~2]{Schecker} seeks to cover the parent interval
by combining families of admissible successors with connected union.
He distinguishes cases according to the parity of $|a|+|b|$ and the
range of the T-ratio.\footnote{In 1988, Perrine~\cite[pp.~IV.114, IV.120, IV.131]{Perrine}
traced an error in Schecker's Lemma~2 to the formula for the T-ratio
of a successor (Hilfssatz~4) and corrected both results.
We reconstructed Schecker's argument before
learning of Perrine's work (see Appendix~\ref{app:schecker}).}

To show that $x\in M$, we seek a sequence $z$ with $\lambda_0(z)=x$
and $\lambda_i(z)\leq x$ for all $i\ne0$. With unrestricted tails
over $\{1,2,3\}$, we can append $1,3,1,3,\ldots$ to the right of
any fixed central block. At successive occurrences of $3$ in this
tail, the values $\lambda_i(z)$ tend to
\[
  3+2[0;\overline{1,3}]=\sqrt{21}.
\]
Thus any upper bound on the noncentral values valid for all such tails
is at least $\sqrt{21}$. To lower this bound, we forbid certain words
on either side of the central digit. We also allow different
subintervals of the same convex hull to serve as T-intervals.
We search for both the admissibility conditions and the families of
successors, independently of the lists in Schecker's Lemma~2.

We start with a finite table of candidate conditions. Each row
specifies two states, a range for a derivative ratio measuring the
relative scales of the two continued fractions, and a subinterval
of the convex hull in relative coordinates. At each stage, a T-interval
is admissible if it satisfies the conditions in at least one remaining row.
For each row, we search for a family of admissible successors whose
union covers the parent interval for every pair of words represented
by the row. We delete rows for which we cannot verify such a covering.
Since other rows may rely on the deleted rows for their successors,
we repeat the test until the table stabilizes
(Figure~\ref{fig:table-search}). The resulting table has the covering
property of Schecker's Lemma~1.

\begin{figure}[htbp]
\centering
\begin{tikzpicture}[x=1cm,y=0.53cm,font=\small,>=stealth]
  \node at (7.5,1.18) {$G_0$};
  \foreach \i in {3,5}
    \fill[black!10] (0,-\i-.5) rectangle (15,-\i+.5);
  \draw[semithick] (0,.6) -- (15,.6) (0,-5.5) -- (15,-5.5);
  \draw[thin] (0,-.5) -- (15,-.5);
  \foreach \x/\heading in {0.6/Row,2.1/States,4.4/Derivative ratio,
      7.5/Relative interval,10.95/Covering verified?,13.9/Rows used}
    \node at (\x,0) {\heading};
  \foreach \id/\s/\t/\v/\lo/\hi/\result/\used [count=\i] in {
      A/1/1/1/0/1/Yes/{$A,D$},
      B/1/2/2/0/{1/16}/Yes/{$C,D$},
      C/2/1/1/{1/4}/{5/16}/No/---,
      D/2/2/3/0/1/Yes/{$A,D$},
      E/1/2/2/{1/2}/{9/16}/No/---}{
    \node at (.6,-\i) {$\id$};
    \node at (2.1,-\i) {$s_{\s},t_{\t}$};
    \node at (4.4,-\i) {$V_{\v}$};
    \node at (7.5,-\i) {$[\lo,\hi]$};
    \node at (10.95,-\i) {\result};
    \node at (13.9,-\i) {\used};
  }
  \draw[->,semithick] (3.1,-5.7) -- (3.1,-7.05)
    node[midway,right,font=\footnotesize] {Delete $C,E$};
  \begin{scope}[shift={(0,-9)}]
    \fill[black!10] (0,-2.5) rectangle (6.2,-1.5);
    \foreach \pos/\titletext/\n in {0/G_1/3,8.8/{G_2=G_3}/2}{
      \begin{scope}[shift={(\pos,0)}]
        \node at (3.1,1.18) {$\titletext$};
        \draw[semithick] (0,.6) -- (6.2,.6) (0,-\n-.5) -- (6.2,-\n-.5);
        \draw[thin] (0,-.5) -- (6.2,-.5);
        \node at (.55,0) {Row};
        \node at (2.65,0) {Covering verified?};
        \node at (5.15,0) {Rows used};
      \end{scope}
    }
    \foreach \pos/\i/\id/\result/\used in {
        0/1/A/Yes/{$A,D$},0/2/B/No/---,0/3/D/Yes/{$A,D$},
        8.8/1/A/Yes/{$A,D$},8.8/2/D/Yes/{$A,D$}}{
      \node at (\pos+.55,-\i) {$\id$};
      \node at (\pos+2.65,-\i) {\result};
      \node at (\pos+5.15,-\i) {\used};
    }
    \draw[->,semithick] (6.4,-1.5) -- (8.6,-1.5)
      node[midway,above,font=\footnotesize] {Delete $B$};
  \end{scope}
\end{tikzpicture}
\par\smallskip
\caption{A schematic example of the search. In $G_0$, we verify a
covering for $B$ using successors represented by $C$ and $D$.
After deleting $C$ and $E$, we can no longer verify a covering for
$B$. The table stabilizes at $G_2$.}
\label{fig:table-search}
\end{figure}

The first interval we found below Hall's ray illustrates how we use
such a table. We forbid the word $31313$ and put
\[
  K(a)=\bigl\{[0;au]:u\in\{1,2,3\}^{\mathbb N},\;
  au\text{ contains no occurrence of }31313\bigr\}.
\]
For $a=322$ and $b=431$, we rescale the convex hull
of $K(a)+K(b)$ to $[0,1]$ and select the part corresponding to
$[1/16,7/8]$. In the original coordinates, this is the T-interval
$J_{1/16,7/8}(322,431)$. Our table expresses it as a union of
admissible T-intervals. Iterating the covering argument and adding
the central digit $4$, we obtain
\[
  [4.52578,\,4.52754]\subseteq 4+J_{1/16,7/8}(322,431)
  \subseteq 4+K(322)+K(431).
\]
Thus we can realize every point of $[4.52578,4.52754]$ as
$\lambda_0(z)$. We verify that $\lambda_i(z)\leq 4.52578$ for
$i\ne0$, which gives the inclusion in $M$. We then concatenate
increasingly long central blocks of $z$, separating consecutive
blocks by the digit $2$, to obtain the inclusion in $L$
(Section~\ref{sec:markov-lagrange}).

We extend this interval in both directions by adjoining overlapping intervals.
By also forbidding $13131$, we reach the left endpoint of $I_1$
and obtain $I_2$ in Theorem~\ref{thm:below}.
To reach Freiman's constant itself, we need an additional construction,
which we describe in Section~\ref{sec:freiman-rows}.

After reviewing continued fractions in Section~\ref{sec:continued-fractions}, we
develop the covering argument in Section~\ref{sec:states}.
Section~\ref{sec:main-proofs} deduces the main results from
Propositions~\ref{prop:hall-ray} and~\ref{prop:below-ray}.
Section~\ref{sec:algorithm} describes the search and verification
algorithms, and Section~\ref{sec:results} verifies the two propositions.
Finally, in Section~\ref{sec:further-questions}, we return to Berstein's
conjecture and ask whether a common mechanism gives rise to all
intervals in the two spectra.

\subsection*{Acknowledgements}

This paper will constitute the main part of my master's thesis at
Kyoto University.
I first learned about the Lagrange and Markov spectra from my advisor,
Professor Masaki Tsukamoto. I am deeply grateful to him for his
thoughtful advice and continued support throughout this research.

I thank Professor Thomas W.~Cusick for taking the time to correspond
with me about Freiman's work. I am also grateful to the library staff
at Kyoto University and the University of Illinois for arranging the
interlibrary loan of Freiman's 1975 book~\cite{Freiman}.

\subsection*{Use of generative AI}

I used generative AI tools, including OpenAI's Codex,\footnote{The
model identifiers recorded in the Codex threads for this project
between July and December 2026 include
\texttt{gpt-5.6-sol}, \texttt{gpt-6-astra}, \texttt{gpt-6-luna},
\texttt{gpt-6.1-sol}, \texttt{gpt-6.2-astra}, \texttt{gpt-6.2-sol}
and \texttt{gpt-6.3-astra}.}
to translate passages from Freiman's work in Russian and Schecker's
paper in German. I also used these tools to write and test the code
for the search and verification procedures described in
Sections~\ref{sec:algorithm} and~\ref{sec:results}, and to draft
and revise the English text of this paper. I take responsibility
for the content of this paper.

\section{Preliminaries on continued fractions}\label{sec:continued-fractions}

For $a_1,a_2,\ldots\in\mathbb N=\{1,2,\ldots\}$ we write
\[
  [0;a_1,a_2,\ldots]
  =\cfrac{1}{a_1+\cfrac{1}{a_2+\cfrac{1}{\ddots}}}
\]
for the corresponding regular continued fraction. For a finite word
$a=a_1\cdots a_n$ we write $|a|=n$ and $[0;a]=[0;a_1,\ldots,a_n]$.
We call the reversed word $a^t=a_n\cdots a_1$ the \emph{transpose} of $a$.
We denote the empty word by $\varepsilon$ and put
$\varepsilon^t=\varepsilon$ and $[0;\varepsilon]=0$.
Juxtaposition denotes concatenation, and an overline denotes infinite
repetition of a block. In particular, if $u=u_1u_2\cdots$ is an infinite
word, then $[0;au]=[0;a_1,\ldots,a_n,u_1,u_2,\ldots]$.

For $1\leq j\leq n$, let $p_j/q_j=[0;a_1,\ldots,a_j]$ be the
$j$th convergent in lowest terms. With the initial values
\[
  p_{-1}=1,\quad p_0=0,\qquad q_{-1}=0,\quad q_0=1,
\]
the convergents satisfy the standard recurrence relations
\begin{equation}\label{eq:convergents}
  p_j=a_jp_{j-1}+p_{j-2},\qquad q_j=a_jq_{j-1}+q_{j-2}.
\end{equation}
We write $p_a=p_n$ and $q_a=q_n$. By \eqref{eq:convergents},
\[
  \begin{pmatrix}0&1\\1&0\end{pmatrix}
  \begin{pmatrix}a_1&1\\1&0\end{pmatrix}
  \cdots
  \begin{pmatrix}a_n&1\\1&0\end{pmatrix}
  =
  \begin{pmatrix}p_n&p_{n-1}\\q_n&q_{n-1}\end{pmatrix}.
\]
Taking determinants gives $p_nq_{n-1}-p_{n-1}q_n=(-1)^{n+1}$.

The first factor, corresponding to the initial zero, interchanges the
rows. We remove it and transpose the product of the remaining factors.
Since each is symmetric, this reverses their order. Restoring the
first factor, we obtain
\[
  \begin{pmatrix}0&1\\1&0\end{pmatrix}
  \begin{pmatrix}a_n&1\\1&0\end{pmatrix}
  \cdots
  \begin{pmatrix}a_1&1\\1&0\end{pmatrix}
  =
  \begin{pmatrix}q_{n-1}&p_{n-1}\\q_n&p_n\end{pmatrix}.
\]
Reading off the first column gives, for $n\geq1$,
\begin{equation}\label{eq:reversed}
  r_a:=\frac{q_{n-1}}{q_n}=[0;a_n,\ldots,a_1]=[0;a^t].
\end{equation}

For $d\in\mathbb N$ and $0\leq t\leq1$, put $F_d(t)=1/(d+t)$ and set
\[
  F_a=F_{a_1}\circ\cdots\circ F_{a_n},\qquad F_\varepsilon(t)=t.
\]
Thus $F_a([0;u])=[0;au]$ for every infinite word $u$.

For $n\geq1$, we have $F_a(t)=[0;a_1,\ldots,a_{n-1},a_n+t]$.
The recurrence \eqref{eq:convergents} also applies when the last
partial quotient is any positive real number. Replacing $a_n$ by
$a_n+t$ in the last step and then differentiating, we obtain
\begin{equation}\label{eq:prefix-map}
  \begin{aligned}
    F_a(t)&=\frac{(a_n+t)p_{n-1}+p_{n-2}}{(a_n+t)q_{n-1}+q_{n-2}}
           =\frac{p_n+p_{n-1}t}{q_n+q_{n-1}t},\\
    F_a'(t)&=\frac{p_{n-1}q_n-p_nq_{n-1}}{(q_n+q_{n-1}t)^2}
            =\frac{(-1)^n}{q_a^2(1+r_at)^2},
  \end{aligned}
\end{equation}
where the last equality follows from the determinant identity and
\eqref{eq:reversed}.
Hence $F_a$ is increasing for even $n$ and decreasing for odd $n$.

Suppose that $[0;a_1,a_2,\ldots]$ and $[0;b_1,b_2,\ldots]$ first
differ at the $j$th digit after the initial zero, with $a_j>b_j$. Then
\[
  [0;a_j,a_{j+1},\ldots]
  <\frac{1}{a_j}\leq\frac{1}{b_j+1}
  <[0;b_j,b_{j+1},\ldots].
\]
Applying $F_{a_1\cdots a_{j-1}}$ preserves the inequality for odd~$j$
and reverses it for even~$j$.

We shall also need a bound on the effect of the tail. Let $f_n$ denote
the $n$th Fibonacci number, with $f_0=0$, $f_1=1$ and
$f_{j+2}=f_{j+1}+f_j$ for $j\geq0$. Since $q_0=1$,
$q_1=a_1\geq1$ and $q_j\geq q_{j-1}+q_{j-2}$ for $j\geq2$,
induction gives $q_n\geq f_{n+1}$. It follows from
\eqref{eq:prefix-map} and the mean value theorem that
\begin{equation}\label{eq:tail-bound}
  |F_a(x)-F_a(y)|\leq\frac{|x-y|}{q_a^2}
  \leq\frac{1}{q_a^2}\leq\frac{1}{f_{n+1}^2}\qquad (x,y\in[0,1]).
\end{equation}
In particular, two continued fractions with the same first $n$ digits
after the initial zero differ by at most $f_{n+1}^{-2}$.

\section{T-intervals and closed tables}\label{sec:states}

\subsection{Forbidden words and sumsets}\label{sec:forbidden-words}

Let $\mathcal F$ be a set of nonempty finite words over $\{1,2,3,4\}$,
called \emph{forbidden words}.
A finite or infinite word over this alphabet is \emph{legal} if it
contains no member of $\mathcal F$ as a consecutive block.
For a legal finite word $a=a_1\cdots a_n$, put
\[
  K(a)=\bigl\{[0;au]:u\in\{1,2,3\}^{\mathbb N},\
  au\text{ is legal}\bigr\}.
\]
The set $K(a)$ is compact since the allowed tails form a closed subset
of $\{1,2,3\}^{\mathbb N}$ and $u\mapsto[0;au]$ is continuous
by \eqref{eq:tail-bound}.

Fix two legal words $a=a_1\cdots a_n$ and $b=b_1\cdots b_k$ and a
digit $c\in\mathbb N$. For tails $u=u_1u_2\cdots$ and $v=v_1v_2\cdots$,
consider the bi-infinite sequence
\[
  z=\ldots,u_2,u_1,a_n,\ldots,a_1,c^*,b_1,\ldots,b_k,v_1,v_2,\ldots,
\]
where the asterisk marks the digit at position zero. Reading outwards
from $c$ gives $au$ on the left and $bv$ on the right. Hence by
\eqref{eq:perron},
\[
  \lambda_0(z)=c+[0;au]+[0;bv].
\]
As $u$ and $v$ vary independently over the allowed tails,
$\lambda_0(z)$ ranges over $c+K(a)+K(b)$.

When $K(a)$ and $K(b)$ are nonempty, denote the convex hull of $K(a)+K(b)$
by $H(a,b)=[\ell(a,b),h(a,b)]$, where
\[
  \ell(a,b)=\min K(a)+\min K(b),\qquad
  h(a,b)=\max K(a)+\max K(b).
\]
Write $W(a,b)=h(a,b)-\ell(a,b)$ for its length.
Since $K(w)\subseteq F_w([0,1])$ for $w=a,b$, it follows from
\eqref{eq:tail-bound} that
\begin{equation}\label{eq:width-bound}
  W(a,b)=\diam K(a)+\diam K(b)
  \leq \frac{1}{q_a^2}+\frac{1}{q_b^2}.
\end{equation}
We seek subintervals of $H(a,b)$ contained in $K(a)+K(b)$.

\subsection{T-intervals and states}

\begin{definition}[T-interval]\label{def:T-interval}
Let $a,b$ be legal words with $K(a)$ and $K(b)$ nonempty.
Following the terminology of Schecker~\cite[Definition~1, p.~123]{Schecker},
we call
\[
  J_{\alpha,\beta}(a,b)
  =[\ell(a,b)+\alpha W(a,b),\ \ell(a,b)+\beta W(a,b)]
\]
the \emph{T-interval} associated with $(a,b)$ and the
\emph{relative interval} $[\alpha,\beta]$, where $0\leq\alpha<\beta\leq1$.
\end{definition}

\begin{definition}[Successor]\label{def:successor}
Let $u,v$ be finite words over $\{1,2,3\}$, at least one of which
is nonempty. Suppose that $au$ and $bv$ are legal and that both
$K(au)$ and $K(bv)$ are nonempty. We call any T-interval
$J_{\alpha',\beta'}(au,bv)$ a \emph{successor} of
$J_{\alpha,\beta}(a,b)$. The relative interval $[\alpha',\beta']$
may be chosen independently of $[\alpha,\beta]$.
Although $H(au,bv)\subseteq H(a,b)$,
the successor need not be contained in $J_{\alpha,\beta}(a,b)$.
\end{definition}

\begin{definition}[State]\label{def:state}
For a legal word $a=a_1\cdots a_n$ with $n\geq2$, let $\sigma(a)$
be the longest suffix of $a$ that is a proper prefix of a word in
$\mathcal F$. If no such suffix exists, put $\sigma(a)=\varepsilon$.
Define
\[
  \kappa(a)=\bigl(\sigma(a),\,n\bmod 2,\,a_{n-1}a_n\bigr).
\]
A \emph{state} is a triple $s=(\kappa,R,\xi)$ consisting of a key
$\kappa$ of the form $\kappa(a)$, a nonempty closed interval
$R\subseteq[0,1]$, and a reference point $\xi\in[0,1]$.
We say that a pair $(a,\eta)$ consisting of a legal word $a$ of length
at least two and a reference point $\eta\in[0,1]$ \emph{belongs to}
the state $s$, and write $(a,\eta)\in s$, if
\[
  \kappa(a)=\kappa,\qquad r_a\in R,\qquad \eta=\xi.
\]
\end{definition}

\begin{example}\label{ex:state}
Let $\mathcal F=\{31313\}$, $a=322$ and $b=431$. Then
\[
  \kappa(a)=(\varepsilon,1,22),\quad r_a=\frac{7}{17},
  \qquad \kappa(b)=(31,1,31),\quad r_b=\frac{13}{17}.
\]
Let $\xi=[0;\overline{1,3,1,3,1,2}]$ and define
\[
  s_a=\bigl((\varepsilon,1,22),\,[9/22,14/33],\,\xi\bigr),
  \qquad
  s_b=\bigl((31,1,31),\,[13/17,19/24],\,\xi\bigr).
\]
Thus the pair $(322,\xi)$ belongs to $s_a$ and the pair $(431,\xi)$
belongs to $s_b$.
\end{example}

\begin{definition}[Derivative ratio]\label{def:derivative-ratio}
Let $a,b$ be nonempty finite words and let $\xi,\eta\in[0,1]$.
We define the \emph{derivative ratio} by
\[
  S_{\xi,\eta}(a,b)
  =\frac{|F_b'(\eta)|}{|F_a'(\xi)|}
  =\left(\frac{q_a(1+r_a\xi)}{q_b(1+r_b\eta)}\right)^2.
\]
\end{definition}

\begin{remark}[Schecker's T-ratio]\label{rem:T-ratio}
Let $\eta_1=[0;\overline{1,3}]$ and $\eta_2=[0;\overline{3,1}]$.
We can express Schecker's T-ratio~\cite[p.~123, (7)]{Schecker} as the
geometric mean of two derivative ratios. In our notation,
\[
  \nu(a,b)
  =\frac{|F_b(\eta_1)-F_b(\eta_2)|}{|F_a(\eta_1)-F_a(\eta_2)|}
  =\sqrt{S_{\eta_1,\eta_1}(a,b)\,S_{\eta_2,\eta_2}(a,b)}.
\]
Indeed, by \eqref{eq:prefix-map}, for any nonempty finite word $w$ and
$x,y\in[0,1]$ we have
\[
  |F_w(x)-F_w(y)|=|x-y|\sqrt{|F_w'(x)F_w'(y)|}.
\]
\end{remark}

\subsection{Admissibility and closed tables}\label{sec:admissibility}

\begin{definition}[Rows and admissible T-intervals]\label{def:row}
A \emph{row} is a quadruple $(s,t,V,[\alpha,\beta])$,
where $s$ and $t$ are states for $\mathcal F$, $V$ is a nonempty compact
interval in $(0,\infty)$, and $[\alpha,\beta]$ is a relative interval.
A \emph{table} $G$ for $\mathcal F$ is a finite set of such rows.
We call its elements the \emph{adopted rows}.

Given a T-interval $J_{\alpha,\beta}(a,b)$, we say that a row
$(s,t,V,[\alpha,\beta])$ \emph{represents} the pair $(a,b)$ and
the T-interval $J_{\alpha,\beta}(a,b)$ if there exist reference
points $\xi,\eta$ such that
\[
  (a,\xi)\in s,\qquad (b,\eta)\in t,\qquad S_{\xi,\eta}(a,b)\in V.
\]
A T-interval is \emph{admissible with respect to $G$} if it is
represented by at least one row of $G$.
\end{definition}

A \emph{closed table} is a table $G$ for which every T-interval admissible
with respect to $G$ is covered by finitely many of its successors
that are also admissible with respect to $G$.

In Section~\ref{sec:main-proofs} we shall use closed tables for
$\mathcal F_1=\{31313\}$ and $\mathcal F_2=\{31313,13131\}$.
We defer their construction and verification to
Sections~\ref{sec:algorithm} and~\ref{sec:results}.

\subsection{Successive coverings}\label{sec:successive-coverings}

\begin{lemma}\label{lem:successive-coverings}
Let $G$ be a closed table for $\mathcal F$.
Every T-interval $J_{\alpha,\beta}(a,b)$ admissible with respect to $G$
satisfies
\[
  J_{\alpha,\beta}(a,b)\subseteq K(a)+K(b).
\]
\end{lemma}

\begin{proof}
Put $J_0=J_{\alpha,\beta}(a,b)$ and fix $x\in J_0$.
By the definition of a closed table, we can recursively choose an
admissible successor $J_{n+1}$ of $J_n$ containing $x$. Write
\[
  J_n=J_{\alpha_n,\beta_n}(A_n,B_n),\qquad (A_0,B_0)=(a,b).
\]
At each step we append digits to at least one of the two words.
Although the intervals $J_n$ need not be nested, we have
\[
  x\in J_{n+1}\subseteq H(A_{n+1},B_{n+1})\subseteq H(A_n,B_n).
\]

We claim that both word lengths tend to infinity. Among the finitely
many ratio intervals $V$ in $G$, let $C_1$ be the smallest left endpoint
and $C_2$ the largest right endpoint. Then $0<C_1\leq C_2<\infty$.
For each $n$, choose reference points $\xi_n,\eta_n$ as in
Definition~\ref{def:row}. By Definition~\ref{def:derivative-ratio}
and the bounds $1\leq 1+r_w t\leq 2$ for $t\in[0,1]$, we have
\[
  \frac{\sqrt{C_1}}{2}
  \leq \frac{q_{A_n}}{q_{B_n}}
  =\sqrt{S_{\xi_n,\eta_n}(A_n,B_n)}
    \frac{1+r_{B_n}\eta_n}{1+r_{A_n}\xi_n}
  \leq 2\sqrt{C_2}.
\]
The lengths $|A_n|$ and $|B_n|$ are nondecreasing and their sum grows
by at least one at each step. Thus at least one length tends to infinity.
Recall from Section~\ref{sec:continued-fractions} that $q_w\geq f_{|w|+1}$,
where $f_j$ denotes the $j$th Fibonacci number. The corresponding
denominator therefore tends to infinity. By the bounds on $q_{A_n}/q_{B_n}$,
so does the other denominator. Hence both lengths tend to infinity.

The words $A_n$ and $B_n$ therefore determine infinite words $au$ and
$bv$, respectively, with $u,v\in\{1,2,3\}^{\mathbb N}$.
Both infinite words are legal. Indeed, if $au$ contained a forbidden
word, then $A_n$ would contain the same word for all sufficiently large
$n$, contradicting the legality of $A_n$. The same argument applies to $bv$.
Thus $[0;au]+[0;bv]$ belongs to $K(A_n)+K(B_n)$ for every $n$.
Since $x$ and this sum both lie in $H(A_n,B_n)$, \eqref{eq:width-bound}
gives
\[
  \bigl|x-([0;au]+[0;bv])\bigr|
  \leq W(A_n,B_n)
  \leq q_{A_n}^{-2}+q_{B_n}^{-2}\longrightarrow 0.
\]
It follows that $x=[0;au]+[0;bv]\in K(a)+K(b)$.
\end{proof}

\section{Proofs of the main results}\label{sec:main-proofs}

\subsection{From sumsets to the Markov spectrum}\label{sec:sumsets-markov}

\begin{definition}[Completion]\label{def:completion}
Let $a=a_1\cdots a_n$ and $b=b_1\cdots b_k$ be legal words and let
$c\in\mathbb N$. A \emph{completion} of $(a,b;c)$ is a bi-infinite
sequence
\[
  z=\ldots,u_2,u_1,a_n,\ldots,a_1,c^*,b_1,\ldots,b_k,v_1,v_2,\ldots
\]
with $z_0=c$ and $u,v\in\{1,2,3\}^{\mathbb N}$ such that $au$ and $bv$
are legal. We impose no forbidden word condition across the center.
\end{definition}

If $J_{\alpha,\beta}(a,b)$ is admissible with respect to a closed
table, Lemma~\ref{lem:successive-coverings} allows us to realize every
$x\in c+J_{\alpha,\beta}(a,b)$ as the central value $\lambda_0(z)$
of a completion $z$ of $(a,b;c)$. To conclude that $x\in M$, it
suffices to show that $\lambda_i(z)\leq x$ for every $i\ne 0$.

\begin{lemma}\label{lem:markov}
Suppose that $J_{\alpha,\beta}(a,b)\subseteq K(a)+K(b)$.
Let $\Theta$ be an upper bound for $\lambda_i(z)$ over all completions
$z$ of $(a,b;c)$ and all $i\ne 0$. Then
\[
  \bigl(c+J_{\alpha,\beta}(a,b)\bigr)\cap[\Theta,\infty)\subseteq M.
\]
\end{lemma}

\begin{proof}
Fix $x\in c+J_{\alpha,\beta}(a,b)$ with $x\geq\Theta$.
Since $x-c\in K(a)+K(b)$, there exists a completion $z$ of
$(a,b;c)$ such that $\lambda_0(z)=x$.
For every $i\ne 0$ we have
$\lambda_i(z)\leq\Theta\leq x$. Hence $\sup_{i\in\mathbb Z}\lambda_i(z)=x$,
so $x\in M$.
\end{proof}

The same bound $\Theta$ applies to every relative interval for the
fixed block $(a,b;c)$. It also applies to $(au',bv';c)$ whenever $u',v'$
are finite words over $\{1,2,3\}$ and $au',bv'$ are legal, since every
completion of the longer block is a completion of $(a,b;c)$.

\subsection{From the Markov spectrum to the Lagrange spectrum}\label{sec:markov-lagrange}

Let $\mathcal F$ be a set of nonempty finite words over $\{1,3\}$ and
suppose that $\mathcal F$ is closed under reversal.
Let $X_{\mathcal F}$ be the set of legal bi-infinite sequences over
$\{1,2,3\}$ and put
\[
  B_{\mathcal F}=\sup_{w\in X_{\mathcal F}}\lambda_0(w).
\]

\begin{lemma}\label{lem:lagrange}
Let $z$ be a completion of $(a,b;c)$ such that
\[
  x=\lambda_0(z)=\sup_{i\in\mathbb Z}\lambda_i(z).
\]
If $x\geq B_{\mathcal F}$, then $x\in L$.
\end{lemma}

\begin{proof}
Put $N=\max\{|a|,|b|\}$ and $C_n=z_{-n}\cdots z_0\cdots z_n$ for $n>N$.
Form a bi-infinite sequence $y$ by setting $y_i=2$ for $i\leq 0$ and
\[
  y_1y_2\cdots=C_{N+1}\,2\,C_{N+2}\,2\,C_{N+3}\,2\cdots .
\]
Let $j_n$ be the position of the central digit of $C_n$ in $y$.
By \eqref{eq:tail-bound},
\[
  |\lambda_{j_n}(y)-x|\leq \frac{2}{f_{n+1}^2},
\]
so $\limsup_{i\to+\infty}\lambda_i(y)\geq x$.

For the reverse inequality, choose a strictly increasing sequence of
positive integers $(i_k)$ such that
\[
  \lim_{k\to\infty}\lambda_{i_k}(y)=\limsup_{i\to+\infty}\lambda_i(y).
\]
For each $k$, choose a center $j_{n_k}$ nearest to $i_k$ and put
$d_k=i_k-j_{n_k}$.

If $(d_k)$ is bounded, we may pass to a subsequence on which $d_k=d$
is constant. Since $n_k\to\infty$, the blocks of any fixed radius
centered at $i_k$ in $y$ and at $d$ in $z$ eventually agree.
Thus \eqref{eq:tail-bound} gives
\[
  \lim_{k\to\infty}\lambda_{i_k}(y)=\lambda_d(z)\leq x.
\]

If $(d_k)$ is unbounded, we may pass to a subsequence on which
$|d_k|\to\infty$. Since $\mathcal F$ is closed under reversal and no
forbidden word contains $2$, it follows from Definition~\ref{def:completion}
that every occurrence of a forbidden word in $y$ must include one of
the centers $j_n$.

Fix a positive integer $R$. For all sufficiently large $k$, we have
$|d_k|>N+R$, so the block $y_{i_k-R}\cdots y_{i_k+R}$ avoids the
central part $z_{-N}\cdots z_N$ of each $C_n$. It is therefore legal
and consists only of digits in $\{1,2,3\}$. Thus the bi-infinite sequence
\[
  w^{(k)}=\ldots 222\,y_{i_k-R}\cdots y_{i_k}^*\cdots y_{i_k+R}\,222\ldots
\]
belongs to $X_{\mathcal F}$. Hence, by \eqref{eq:tail-bound},
\[
  \lambda_{i_k}(y)
  \leq \lambda_0(w^{(k)})+\frac{2}{f_{R+1}^2}
  \leq B_{\mathcal F}+\frac{2}{f_{R+1}^2}.
\]
Letting first $k\to\infty$ and then $R\to\infty$ gives
$\lim_{k\to\infty}\lambda_{i_k}(y)\leq B_{\mathcal F}\leq x$.
In either case, $\limsup_{i\to+\infty}\lambda_i(y)=x$.
\end{proof}

\begin{remark}
For the inclusions in Theorems~\ref{thm:freiman}~\textup{(\ref{item:ray})}
and~\ref{thm:below},
one can also appeal to the result of Matheus and Moreira
\cite[Corollary~1.5]{MM} that $\operatorname{int}M=\operatorname{int}L$.
Indeed, if $I\subseteq M$ is an interval of positive length, then
$\operatorname{int}I\subseteq\operatorname{int}L$. Since $L$ is closed,
it follows that $I\subseteq L$.
\end{remark}

\subsection{Hall's ray}\label{sec:hall-ray}

To prove Theorem~\ref{thm:freiman}~\textup{(\ref{item:ray})}, it suffices
to realize the values in
$[c_{\mathrm F},c_{\mathrm F}+1]$ as maxima at the center of suitable
completions. The following lemma allows us to increase such a maximum
by any positive integer.

\begin{lemma}\label{lem:central-shift}
Let $z\in\mathbb N^{\mathbb Z}$ satisfy
$\lambda_0(z)=\sup_{i\in\mathbb Z}\lambda_i(z)$.
For a positive integer $k$, let $z'$ be obtained from $z$ by replacing
$z_0$ by $z_0+k$. Then
\[
  \sup_{i\in\mathbb Z}\lambda_i(z')=\lambda_0(z')=\lambda_0(z)+k.
\]
\end{lemma}

\begin{proof}
Clearly $\lambda_0(z')=\lambda_0(z)+k$. For $i\ne 0$, only one of the
two continued fractions in $\lambda_i(z)$ changes, and its value lies
in $(0,1)$ both before and after the change. Hence
\[
  \lambda_i(z')<\lambda_i(z)+1\leq\lambda_0(z)+k=\lambda_0(z').
  \qedhere
\]
\end{proof}

We now take $\mathcal F=\mathcal F_1=\{31313\}$.
Row $j$ of Table~\ref{tab:hall-ray} in Appendix~\ref{app:hall-ray}
specifies a T-interval $J=J_{p/32,q/32}(a,b)$, a central digit $c$
and an interval $[L_j,U_j]$.

For example, the first row gives
\[
  a=32113,\qquad b=4322,\qquad c=4,\qquad
  [\alpha,\beta]=[0,1/8].
\]
By the alternating order of continued fractions
(Section~\ref{sec:continued-fractions}), we minimize each continued
fraction by choosing the largest legal digit at odd positions and
the smallest at even positions, counting from the start of the word.
Thus we alternate $3$ and $1$, except that after $3131$ we must choose
$2$ in place of $3$ to avoid $31313$. This gives
\[
  \min K(a)=[0;32113\overline{131213}],\qquad
  \min K(b)=[0;4322\overline{313121}].
\]
Evaluating the periodic tails by \eqref{eq:prefix-map}, we obtain
\[
  4+\ell(a,b)
  =4+[0;32113\overline{131213}]+[0;4322\overline{313121}]
  =c_{\mathrm F}.
\]
Hence the first row gives an interval starting at Freiman's constant,
\[
  4+J_{0,1/8}(a,b)
  =\left[c_{\mathrm F},\,c_{\mathrm F}+\frac{W(a,b)}{8}\right].
\]

We defer the verification of the following proposition to
Section~\ref{sec:computational-verification}.

\begin{proposition}\label{prop:hall-ray}
We have $B_{\mathcal F_1}<c_{\mathrm F}$.
For each of the $54$ rows of Table~\ref{tab:hall-ray},
\[
  J\subseteq K(a)+K(b),\qquad [L_j,U_j]\subseteq c+J.
\]
Moreover, every completion $z$ of $(a,b;c)$ satisfies
$\lambda_i(z)\leq L_j$ for all $i\ne 0$.
\end{proposition}

\begin{proof}[Proof of Theorem~\ref{thm:freiman}~\textup{(\ref{item:ray})}]
Consecutive intervals in the table overlap. Since $L_1=c_{\mathrm F}$
and $U_{54}=5.528909437>c_{\mathrm F}+1$, they cover
$[c_{\mathrm F},c_{\mathrm F}+1]$.
Given $t\geq c_{\mathrm F}$, put $k=\lfloor t-c_{\mathrm F}\rfloor$.
Then $x=t-k$ lies in $[c_{\mathrm F},c_{\mathrm F}+1)$ and hence in
one of the intervals $[L_j,U_j]$.

By Proposition~\ref{prop:hall-ray} and the proof of
Lemma~\ref{lem:markov}, there is a completion $z$ of the corresponding
$(a,b;c)$ with $\lambda_0(z)=\sup_i\lambda_i(z)=x$.
Replacing $c$ by $c+k$ gives a completion $z'$ of $(a,b;c+k)$ with
\[
  \lambda_0(z')=\sup_i\lambda_i(z')=x+k=t
\]
by Lemma~\ref{lem:central-shift} if $k>0$ and trivially if $k=0$.
Thus $t\in M$. Since $t\geq c_{\mathrm F}>B_{\mathcal F_1}$,
Lemma~\ref{lem:lagrange} gives $t\in L$ as well.
\end{proof}

\subsection{Intervals below Hall's ray}\label{sec:below-ray}

We first found the interval $[4.52578,4.52754]$ using a single
T-interval for $\mathcal F_1=\{31313\}$. In row $6$ of
Table~\ref{tab:below-ray} in Appendix~\ref{app:below-ray}, we take
\[
  a=322,\qquad b=431,\qquad c=4,\qquad [\alpha,\beta]=[1/16,7/8]
\]
and obtain
\[
  [4.52578,\,4.52754]\subseteq [L_6,U_6]\subseteq 4+J_{1/16,7/8}(322,431).
\]
The other $13$ rows in the first group extend this interval in both
directions. The resulting left endpoint $L_1$ is within $10^{-12}$ of
$B_{\mathcal F_1}$.

To extend the interval further to the left using
Lemma~\ref{lem:lagrange}, we need a smaller value of $B_{\mathcal F}$.
We therefore also forbid $13131$, taking
$\mathcal F_2=\{31313,13131\}$. This restricts the possible
continuations in $K(a)$ and $K(b)$, but lowers $B_{\mathcal F}$
enough to reach both the left endpoint of $I_1$ and the interval $I_2$.

As in Section~\ref{sec:hall-ray}, write $J=J_{p/32,q/32}(a,b)$ for
the T-interval in row $j$. We use $\mathcal F_1$ for rows $1$--$14$
and $\mathcal F_2$ for rows $15$--$24$. The following proposition
will be verified in Section~\ref{sec:computational-verification}.

\begin{proposition}\label{prop:below-ray}
We have
\[
  B_{\mathcal F_1}=\frac{4\sqrt{462}}{19}=4.525091633727\ldots,\qquad
  B_{\mathcal F_2}=\frac{4\sqrt{41667}}{181}=4.511048877942\ldots .
\]
For each row of Table~\ref{tab:below-ray}, with the corresponding
set $\mathcal F$ of forbidden words,
\[
  J\subseteq K(a)+K(b),\qquad [L_j,U_j]\subseteq c+J,\qquad
  B_{\mathcal F}\leq L_j.
\]
Moreover, every completion $z$ of $(a,b;c)$ satisfies
$\lambda_i(z)\leq L_j$ for all $i\ne 0$.
\end{proposition}

\begin{proof}[Proof of Theorem~\ref{thm:below}]
Fix a row $j$ and let $x\in[L_j,U_j]$. By
Proposition~\ref{prop:below-ray} and the proof of Lemma~\ref{lem:markov},
there is a completion $z$ of $(a,b;c)$ with
$\lambda_0(z)=\sup_i\lambda_i(z)=x$. Since $x\geq B_{\mathcal F}$,
Lemma~\ref{lem:lagrange} gives $x\in L$ as well. Thus
$[L_j,U_j]\subseteq L\cap M$.

Within each of the three groups in Table~\ref{tab:below-ray},
consecutive intervals overlap. Rows $1$--$14$ and $15$--$21$ give,
respectively,
\begin{align*}
  [L_1,U_{14}]&=[4.525091633728,\,4.527629382710],\\
  [L_{15},U_{21}]&=[4.521733145793,\,4.525320239575].
\end{align*}
Both intervals contain $4.5252$, so their union contains $I_1$.
Finally, rows $22$--$24$ give
\[
  I_2\subseteq [L_{22},U_{24}]
  =[4.511048877943,\,4.520265261347]\subseteq L\cap M.
  \qedhere
\]
\end{proof}

\section{Finding and verifying closed tables}\label{sec:algorithm}

\subsection{State transitions}\label{sec:state-transitions}

Given a row $(s,t,V,[\alpha,\beta])$ of a table $G$, we seek successors
that are admissible for every pair of words represented by the row.
We can compute the effect of appending a word on each side separately,
before choosing the rows of $G$. In this section we assume that
$\mathcal F$ is finite and that every legal word has an infinite legal
continuation over $\{1,2,3\}$. For $\mathcal F_1$ and $\mathcal F_2$
we can always append an infinite string of $2$'s.

Fix a state $s=(\kappa,R,\xi)$ and let $(a,\xi)\in s$, where
$a=a_1\cdots a_n$. Recall that
\[
  \kappa=(\sigma(a),n\bmod 2,a_{n-1}a_n).
\]
Let $u$ be a finite word over $\{1,2,3\}$, possibly empty.
By the maximality of $\sigma(a)$, it suffices to
inspect $\sigma(a)u$ to decide whether $au$ is legal and, if so, to
find $\sigma(au)$. Thus $\kappa$ and $u$ determine the new key $\kappa(au)$.

Since $(au)^t=u^t a^t$, it follows from \eqref{eq:reversed} that
\[
  r_{au}=[0;u^t a^t]=F_{u^t}(r_a).
\]
For a state $s'=(\kappa',R',\xi')$, we record the transition
$s\xrightarrow{u}s'$ if $au$ is legal and
\[
  \kappa(au)=\kappa',\qquad F_{u^t}(R)\subseteq R'.
\]
Since $F_{u^t}$ is monotone, it suffices to check the
inclusion at the endpoints of $R$. This ensures that $(au,\xi')\in s'$
whenever $(a,\xi)\in s$. Note that $s$ and $u$ uniquely determine
the new key $\kappa'$, but need not determine the state $s'$.
Any closed interval $R'\subseteq[0,1]$ containing $F_{u^t}(R)$
and any reference point $\xi'\in[0,1]$ are allowed.

For the comparison of endpoints in Section~\ref{sec:comparison}, we
also record the two tails $x_0(u),x_1(u)$ defined by
\[
  F_a(x_0(u))=\min K(au),\qquad F_a(x_1(u))=\max K(au).
\]
Write $x_i(u)=[0;uw_i]$. By the alternating order of continued
fractions, $\kappa(au)$ determines both $w_0$ and $w_1$. For
$\mathcal F_1$ and $\mathcal F_2$, all forbidden words have length
five, so the choice of each successive digit depends only on the
preceding four digits and the parity of its position. Thus both
continuations are eventually periodic.

For a finite word $u$ over $\{1,2,3\}$ and reference points
$\xi,\xi'\in[0,1]$, define
\[
  d_{u,\xi,\xi'}(r):=|F_u'(\xi')|
  \left(\frac{1+r\xi}{1+rF_u(\xi')}\right)^2,
  \qquad r\in[0,1].
\]

\begin{lemma}\label{lem:derivative-scale}
Let $(a,\xi)\in s$ and suppose that $s\xrightarrow{u}s'$, where
$\xi'$ is the reference point of $s'$. Then
\begin{equation}\label{eq:derivative-scale}
  \frac{|F_{au}'(\xi')|}{|F_a'(\xi)|}
  =d_{u,\xi,\xi'}(r_a).
\end{equation}
The function $d_{u,\xi,\xi'}$ is monotone on $[0,1]$.
\end{lemma}

\begin{proof}
Since $F_{au}=F_a\circ F_u$, the chain rule gives
\[
  \frac{|F_{au}'(\xi')|}{|F_a'(\xi)|}
  =|F_u'(\xi')|\frac{|F_a'(F_u(\xi'))|}{|F_a'(\xi)|}.
\]
Substituting \eqref{eq:prefix-map} gives \eqref{eq:derivative-scale}.
Monotonicity follows since the fraction $(1+r\xi)/(1+rF_u(\xi'))$
is positive and its derivative has the sign of $\xi-F_u(\xi')$.
\end{proof}

Fix a left transition $s\xrightarrow{u}s'$ and a right transition
$t\xrightarrow{v}t'$, with $u,v$ not both empty. Let $\xi,\xi'$
and $\eta,\eta'$ be the reference points of $s,s'$ and $t,t'$,
respectively. For $(a,\xi)\in s$ and $(b,\eta)\in t$,
\eqref{eq:derivative-scale} gives
\begin{equation}\label{eq:ratio-transition}
  \begin{aligned}
    S_{\xi',\eta'}(au,bv)
    &=\frac{|F_{bv}'(\eta')|}{|F_{au}'(\xi')|}\\
    &=\frac{|F_b'(\eta)|\,d_{v,\eta,\eta'}(r_b)}
           {|F_a'(\xi)|\,d_{u,\xi,\xi'}(r_a)}\\
    &=S_{\xi,\eta}(a,b)\,
      \frac{d_{v,\eta,\eta'}(r_b)}{d_{u,\xi,\xi'}(r_a)}.
  \end{aligned}
\end{equation}
Write $R_s$ and $R_t$ for the intervals of $s$ and $t$, and define
\[
  V'=\left\{
    z\,\frac{d_{v,\eta,\eta'}(y)}{d_{u,\xi,\xi'}(x)}
    \;\middle|\; (x,y,z)\in R_s\times R_t\times V
  \right\}.
\]
If $S_{\xi,\eta}(a,b)\in V$, then \eqref{eq:ratio-transition} gives
$S_{\xi',\eta'}(au,bv)\in V'$.
By Lemma~\ref{lem:derivative-scale}, the minimum and maximum of $V'$
are attained at vertices of the box $R_s\times R_t\times V$.
If $d_{u,\xi,\xi'}$ and $d_{v,\eta,\eta'}$ have the same constant
value, then $V'=V$.

Thus $J_{\alpha',\beta'}(au,bv)$ is admissible if we can find
$V_1,\ldots,V_m$ such that
\[
  V'\subseteq\bigcup_{i=1}^m V_i,\qquad
  (s',t',V_i,[\alpha',\beta'])\in G\quad(1\leq i\leq m).
\]

\subsection{Comparison of endpoints}\label{sec:comparison}

To check that a T-interval is covered by its successors, we need to
compare their endpoints uniformly over all pairs of words represented
by a given row. We first consider two continued fractions with a common
prefix $a$.

\begin{lemma}\label{lem:normalized-difference}
Let $a$ be a nonempty finite word and let $x,y,\xi\in[0,1]$. Then
\begin{equation}\label{eq:normalized-difference}
  \frac{F_a(x)-F_a(y)}{|F_a'(\xi)|}
  =(-1)^{|a|}(x-y)
    \frac{(1+r_a\xi)^2}{(1+r_ax)(1+r_ay)}.
\end{equation}
\end{lemma}

\begin{proof}
Put $n=|a|$. By \eqref{eq:prefix-map} and the identity
$p_{n-1}q_n-p_nq_{n-1}=(-1)^n$, we have
\[
  F_a(x)-F_a(y)
  =\frac{(-1)^n(x-y)}{(q_n+q_{n-1}x)(q_n+q_{n-1}y)}
  =\frac{(-1)^n(x-y)}{q_a^2(1+r_ax)(1+r_ay)}.
\]
Dividing by $|F_a'(\xi)|=1/(q_a^2(1+r_a\xi)^2)$ gives
\eqref{eq:normalized-difference}.
\end{proof}

The factor $q_a^2$ cancels, so for fixed $x,y,\xi$ the normalized
difference depends on $a$ only through the parity of $|a|$ and $r_a$.
If $(a,\xi)$ belongs to a state $s=(\kappa,R,\xi)$, the parity is
fixed by $\kappa$ and $r_a\in R$. To bound the right-hand side of
\eqref{eq:normalized-difference} uniformly on $R$, we bound the two
factors
\[
  \frac{1+r\xi}{1+rx},\qquad \frac{1+r\xi}{1+ry}
\]
separately. Each is monotone in $r$, so it suffices to evaluate
each factor at the endpoints of $R$. Since both factors are positive,
the product of their minima is a lower bound for their product, and
the product of their maxima is an upper bound. These bounds need not
be sharp.

Fix a row $(s,t,V,[\alpha,\beta])$ and write $V=[V_-,V_+]$.
Let $(a,\xi)\in s$ and $(b,\eta)\in t$ with $S_{\xi,\eta}(a,b)\in V$.
For legal extensions $au,bv$, let $x_0(u),x_1(u)$ be as in
Section~\ref{sec:state-transitions}, and define $y_0(v),y_1(v)$
analogously for $b$. For $0\leq\gamma\leq1$, put
\[
  \begin{aligned}
    A_u(\gamma)&=(1-\gamma)\min K(au)+\gamma\max K(au)\\
               &=(1-\gamma)F_a(x_0(u))+\gamma F_a(x_1(u)),\\
    B_v(\gamma)&=(1-\gamma)\min K(bv)+\gamma\max K(bv)\\
               &=(1-\gamma)F_b(y_0(v))+\gamma F_b(y_1(v)).
  \end{aligned}
\]
The point at relative position $\gamma$ in $H(au,bv)$ is given by
\[
  E_{u,v}(\gamma):=\ell(au,bv)+\gamma W(au,bv)
  =A_u(\gamma)+B_v(\gamma).
\]
Thus the parent T-interval and its successor can be written as
\[
  \begin{aligned}
    J_{\alpha,\beta}(a,b)
      &=[E_{\varepsilon,\varepsilon}(\alpha),E_{\varepsilon,\varepsilon}(\beta)],\\
    J_{\alpha',\beta'}(au,bv)
      &=[E_{u,v}(\alpha'),E_{u,v}(\beta')].
  \end{aligned}
\]

To compare two endpoints, we divide their difference by $|F_a'(\xi)|$.
By Definition~\ref{def:derivative-ratio},
\begin{equation}\label{eq:endpoint-comparison}
  \frac{E_{u,v}(\gamma)-E_{u',v'}(\gamma')}{|F_a'(\xi)|}
  =\frac{A_u(\gamma)-A_{u'}(\gamma')}{|F_a'(\xi)|}
  +S_{\xi,\eta}(a,b)\,
   \frac{B_v(\gamma)-B_{v'}(\gamma')}{|F_b'(\eta)|}.
\end{equation}
After collecting terms with equal tails, $A_u(\gamma)-A_{u'}(\gamma')$
has at most four terms whose coefficients sum to zero. To apply
Lemma~\ref{lem:normalized-difference}, we write
\[
  A_u(\gamma)-A_{u'}(\gamma')
  =\sum_{i=1}^k c_i\bigl(F_a(z_i)-F_a(w_i)\bigr),
  \qquad c_i>0,\quad 0\leq k\leq 3.
\]
Indeed, given two terms $pF_a(x)$ and $-qF_a(y)$ with $p,q>0$, we
extract $\delta(F_a(x)-F_a(y))$, where $\delta=\min\{p,q\}$.
Each step eliminates at least one term and preserves the zero sum
of the remaining coefficients. The last two terms therefore give
a single difference with a positive coefficient. If all terms cancel
initially, we take $k=0$. We treat $B_v(\gamma)-B_{v'}(\gamma')$
in the same way.

\begin{samepage}
Applying \eqref{eq:normalized-difference} term by term for $r_a\in R_s$
and $r_b\in R_t$, we obtain uniform lower bounds
\[
  \frac{A_u(\gamma)-A_{u'}(\gamma')}{|F_a'(\xi)|}\geq L_a,\qquad
  \frac{B_v(\gamma)-B_{v'}(\gamma')}{|F_b'(\eta)|}\geq L_b.
\]
Since $0<V_-\leq S_{\xi,\eta}(a,b)\leq V_+$,
\eqref{eq:endpoint-comparison} gives
\[
  \frac{E_{u,v}(\gamma)-E_{u',v'}(\gamma')}{|F_a'(\xi)|}
  \geq L_a+\min\{V_-L_b,V_+L_b\}.
\]
We compute these bounds using interval arithmetic with outward rounding
(Appendix~\ref{app:implementation}).
A nonnegative lower bound proves $E_{u,v}(\gamma)\geq E_{u',v'}(\gamma')$
for every pair represented by the row. A negative lower bound is
inconclusive.
\end{samepage}

For example, take $a=322$, $b=431$ and $\mathcal F=\mathcal F_1$
as in Section~\ref{sec:below-ray}. Compare the left endpoints of
$J_{1/16,7/8}(a,b)$ and $J_{1/16,31/32}(a,b1)$.
The two $A_\varepsilon(1/16)$ terms cancel. Since the minimizing
continuation after $431$ starts with $1$, we also have
$y_0(\varepsilon)=y_0(1)$. The remaining coefficients on the right
are $1/16$ and $-1/16$, so a single step with $\delta=1/16$ gives
\[
  E_{\varepsilon,\varepsilon}(1/16)-E_{\varepsilon,1}(1/16)
  =\frac{F_b(y_1(\varepsilon))-F_b(y_1(1))}{16}\geq0,
\]
where the inequality follows from $K(b1)\subseteq K(b)$.

\subsection{A covering criterion}\label{sec:covering-criterion}

We give a sufficient condition for $G$ to be a closed table.
All rows $(s,t,V,[\alpha,\beta])\in G$ with the same $s,t,V$ share
the same candidates for admissible successors. Whether these successors
cover the parent T-interval may depend on $[\alpha,\beta]$.

For $(a,\xi)\in s$ and $(b,\eta)\in t$ with $S_{\xi,\eta}(a,b)\in V$,
we consider finitely many ways of extending one or both words, such as
\[
  (a1,b),\qquad (a,b2),\qquad (a1,b3),\qquad (a12,b3).
\]
For each pair of transitions $s\xrightarrow{u}s'$ and
$t\xrightarrow{v}t'$, we use Section~\ref{sec:state-transitions}
to find admissible successors $J_{\alpha',\beta'}(au,bv)$.
For this fixed pair of transitions, we merge relative intervals
that overlap or share an endpoint. For example,
\[
  J_{2/32,4/32}(a1,b)\cup J_{3/32,5/32}(a1,b)
  =J_{2/32,5/32}(a1,b).
\]
We thus obtain a finite family of T-intervals
\[
  J_i=J_{\alpha_i,\beta_i}(au_i,bv_i)=[\ell_i,h_i]
  \qquad (1\leq i\leq N),
\]
each of which is a union of admissible successors.

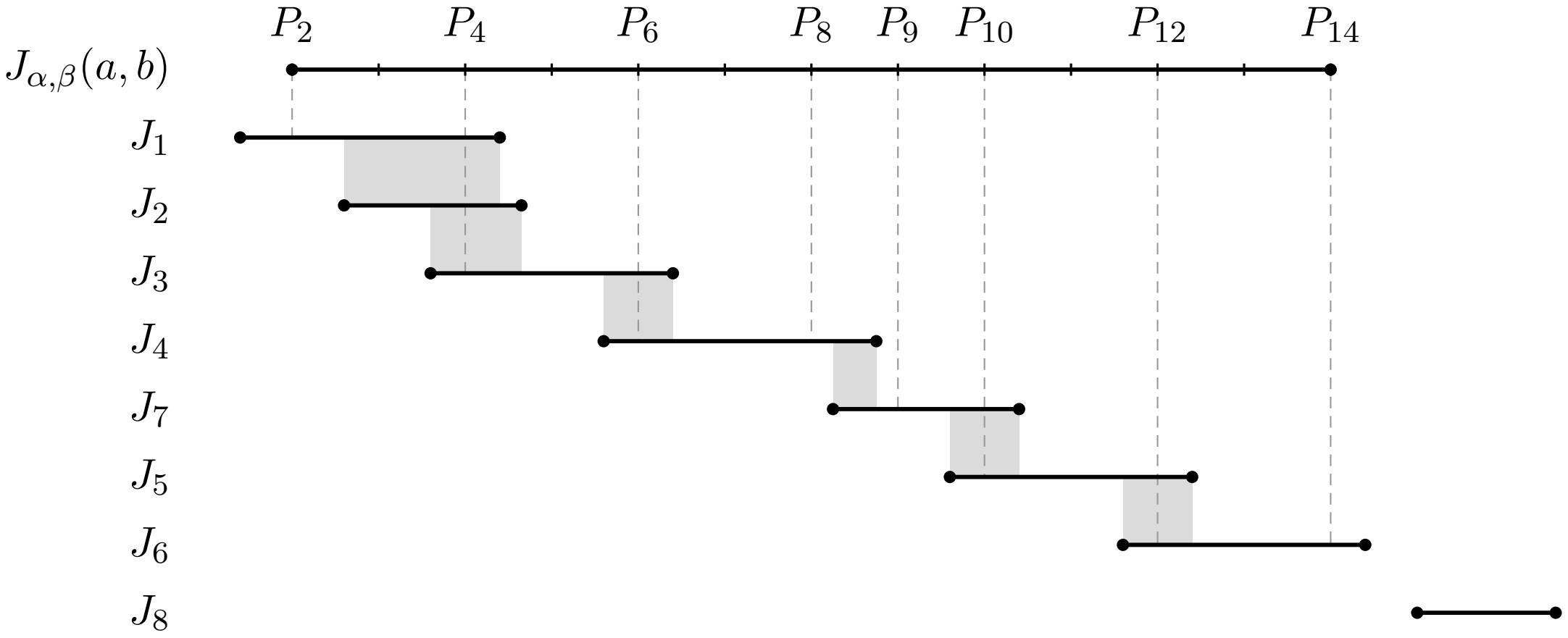
\begin{figure}[H]
\centering
\begin{tikzpicture}[x=0.79cm,y=0.62cm,font=\small,
    segment/.style={line width=1.1pt},
    guide/.style={black!40,thin,densely dashed}]
  \foreach \lo/\hi/\top/\bottom in {2.6/4.4/1/2,3.6/4.65/2/3,
      5.6/6.4/3/4,8.25/8.75/4/5,9.6/10.4/5/6,11.6/12.4/6/7}
    \fill[black!14] (\lo,-\top) rectangle (\hi,-\bottom);
  \foreach \k/\bottom in {2/-1,4/-3,6/-4,8/-4,9/-5,10/-6,12/-7,14/-7}{
    \draw[guide] (\k,0) -- (\k,\bottom);
    \node[above=3pt] at (\k,0) {$P_{\k}$};
  }
  \node[left=5pt] at (1,0) {$J_{\alpha,\beta}(a,b)$};
  \draw[segment] (2,0) -- (14,0);
  \foreach \k in {2,...,14}
    \draw[line width=0.6pt] (\k,-0.09) -- (\k,0.09);
  \foreach \i/\lo/\hi [count=\rownum] in {1/1.4/4.4,2/2.6/4.65,
      3/3.6/6.4,4/5.6/8.75,7/8.25/10.4,5/9.6/12.4,6/11.6/14.4,8/15/16.6}{
    \node[left=5pt] at (1,-\rownum) {$J_{\i}$};
    \draw[segment] (\lo,-\rownum) -- (\hi,-\rownum);
    \foreach \x in {\lo,\hi} \fill (\x,-\rownum) circle (1.6pt);
  }
  \foreach \x in {2,14} \fill (\x,0) circle (1.6pt);
\end{tikzpicture}
\caption{A covering of the parent interval $[P_2,P_{14}]$. Shading
shows the overlaps of successive intervals in the diagram. The ticks
mark the points $P_k$ defined in Section~\ref{sec:testing-covering-criterion}.}
\label{fig:covering-chain}
\end{figure}

We seek a chain $J_{i_1},\ldots,J_{i_m}$ of overlapping intervals
that reaches both ends of the parent T-interval
(Figure~\ref{fig:covering-chain}). The row $(s,t,V,[\alpha,\beta])$
passes the \emph{covering criterion} if we can verify the following
two conditions for some such chain with $m\geq1$.
\begin{gather}
  J_{i_k}\cap J_{i_{k+1}}\ne\varnothing
  \qquad (1\leq k<m),\label{eq:successor-overlap}\\
  \ell_{i_1}\leq E_{\varepsilon,\varepsilon}(\alpha),\qquad
  h_{i_m}\geq E_{\varepsilon,\varepsilon}(\beta).\label{eq:covering-criterion}
\end{gather}
For fixed extensions, the states $s,t$ determine the parities of
$|a|,|b|$ and the tails used in the endpoint comparisons.
By Section~\ref{sec:comparison}, the normalized differences then
depend on $a,b$ only through $r_a,r_b$ and $S_{\xi,\eta}(a,b)$.
Bounding these differences uniformly over $R_s\times R_t\times V$
allows us to verify the same chain for every pair of words represented
by the row.

By \eqref{eq:successor-overlap}, the union of the intervals in the
chain is an interval, and by \eqref{eq:covering-criterion} it contains
$J_{\alpha,\beta}(a,b)$. Since each $J_{i_k}$ is a finite union of
admissible successors, $G$ is a closed table if every row passes
the covering criterion.

\subsection{Testing the covering criterion}\label{sec:testing-covering-criterion}

To find a chain as in Section~\ref{sec:covering-criterion}, we
construct a graph with one vertex for each
$J_i$. We add an edge between $i$ and $j$ whenever we verify that
$J_i\cap J_j\ne\varnothing$. A path between two vertices gives a
chain satisfying \eqref{eq:successor-overlap}.

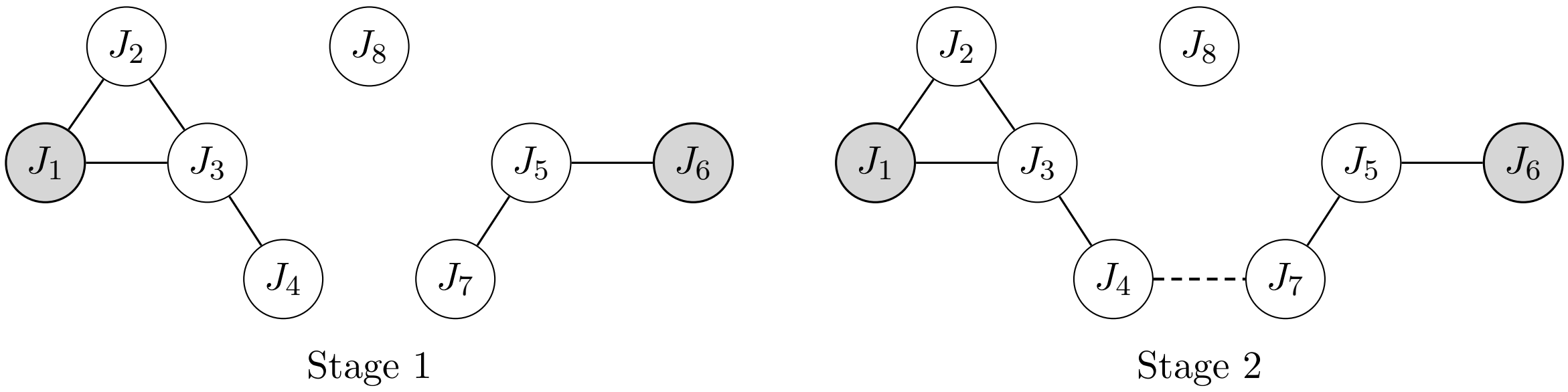
\begin{figure}[H]
\centering
\begin{tikzpicture}[font=\small,
    vertex/.style={circle,draw,minimum size=7.8mm,inner sep=1pt},
    extreme/.style={vertex,fill=black!16,semithick}]
  \foreach \stage/\offset in {1/0,2/8.2}{
    \begin{scope}[xshift=\offset cm]
      \node[extreme] (j\stage1) at (0,0) {$J_1$};
      \node[extreme] (j\stage6) at (6.4,0) {$J_6$};
      \foreach \i/\x/\y in {2/0.8/1.15,3/1.6/0,4/2.35/-1.15,
                            5/4.8/0,7/4.05/-1.15,8/3.2/1.15}
        \node[vertex] (j\stage\i) at (\x,\y) {$J_{\i}$};
      \foreach \a/\b in {1/2,1/3,2/3,3/4,7/5,5/6}
        \draw[semithick] (j\stage\a) -- (j\stage\b);
      \node[below] at (3.2,-1.72) {Stage \stage};
    \end{scope}
  }
  \draw[thick,densely dashed] (j24) -- (j27);
\end{tikzpicture}
\caption{The shaded vertices $J_1$ and $J_6$ reach the left and right
ends of the parent interval, respectively. The dashed edge added in
the second stage joins their components.}
\label{fig:covering-graph}
\end{figure}

Figure~\ref{fig:covering-graph} shows how we construct the graph
for Figure~\ref{fig:covering-chain} in two stages. Let
$\gamma_0<\cdots<\gamma_n$ be the distinct endpoints of all candidate
relative intervals and put $P_k=E_{\varepsilon,\varepsilon}(\gamma_k)$.

In the first stage, we use two binary searches for each $J_i$ to find
indices $p_i$ and $q_i$ for which we can verify that
\[
  \ell_i\leq P_{p_i},\qquad P_{q_i}\leq h_i.
\]
An inconclusive comparison may cause us to miss a point, but
$[P_{p_i},P_{q_i}]\subseteq J_i$ whenever both indices are recorded
and $p_i\leq q_i$. We join vertices whose ranges share a point $P_k$.
In Figure~\ref{fig:covering-chain}, $J_1,J_2,J_3$ all contain $P_4$,
and $J_3,J_4$ both contain $P_6$. Thus $J_1,\ldots,J_4$ together
cover $[P_2,P_8]$. Similarly, $J_7,J_5,J_6$ cover $[P_9,P_{14}]$.

In each connected component, choose $i$ with the smallest recorded
$p_i$ and $j$ with the largest recorded $q_j$, provided both exist.
For every row with $\gamma_{p_i}\leq\alpha<\beta\leq\gamma_{q_j}$,
a path from $i$ to $j$ then gives a chain satisfying
\eqref{eq:covering-criterion}.
Once the covering criterion has been verified for every adopted row
with the given $s,t,V$, no further edges need to be examined.

Two intervals may overlap for every pair of words represented by
the row even though no single index $k$ satisfies $P_k\in J_i\cap J_j$
for all such pairs. If any rows remain, we proceed to the second
stage. For vertices $i,j$ in different components, we test directly
whether
\[
  h_i\geq\ell_j,\qquad h_j\geq\ell_i.
\]
If both inequalities are verified, we join the two components,
update their extreme indices and repeat the covering test.
In Figure~\ref{fig:covering-chain}, $J_4$ and $J_7$ overlap between
$P_8$ and $P_9$. The dashed edge in Figure~\ref{fig:covering-graph}
therefore completes the chain $J_1,J_3,J_4,J_7,J_5,J_6$ covering
$[P_2,P_{14}]$. The vertex $J_8$ remains isolated.

\begin{remark}
One could construct the graph using only the direct overlap test
of the second stage, checking \eqref{eq:covering-criterion} separately
at the two ends of the parent T-interval. The first stage allows us
to skip direct comparisons between intervals already connected
through common points $P_k$.
\end{remark}

\subsection{Search and verification}\label{sec:search-verification}

We describe a method for finding a nonempty closed table. Fix finite
sets of states, ratio intervals and relative intervals, and let $G_0$
consist of all candidate rows formed from these sets. We also fix a
finite list of pairs of extensions to try. The choices used in our
computations are described in Section~\ref{sec:results}.

Starting with $G_0$, we successively delete rows according to the rule
\begin{equation}\label{eq:table-search}
  G_{n+1}=\{g\in G_n\mid
  g\text{ passes the covering criterion with respect to }G_n\}.
\end{equation}
At each step we keep $G_n$ fixed until all its rows have been tested.
A row may pass the test using a successor whose admissibility depends
on a row deleted at this step. We therefore test the surviving rows
again with respect to $G_{n+1}$ whenever a deletion occurs
(Figure~\ref{fig:table-search}).

Since $G_0$ is finite and $G_{n+1}\subseteq G_n$, we eventually reach
an empty table or a nonempty table $G_N$ with $G_{N+1}=G_N$.
In the latter case, every row of $G_N$ passes the test with respect
to $G_N$ itself, so $G_N$ is a closed table by
Section~\ref{sec:covering-criterion}. The criterion is only sufficient.
In particular, deleting a row does not rule out the existence of a
covering, and we make no claim that $G_N$ is maximal.

To verify a given nonempty table $G$, it suffices to apply
\eqref{eq:table-search} once with $G_0=G$ and check that $G_1=G$.
This verification is independent of how $G$ was obtained and
requires no record of the search.

\section{Computational verification}\label{sec:results}

\subsection{Construction of the ordinary tables}\label{sec:ordinary-tables}

We apply the search of Section~\ref{sec:search-verification} to
$\mathcal F_1$ and $\mathcal F_2$, obtaining two \emph{ordinary tables}.

We first enumerate the keys $\kappa(a)$ arising from legal words $a$
over $\{1,2,3\}$ of length at least two. Ignoring parity
for the moment, we have $3^2=9$ possibilities when $|\sigma(a)|\leq2$,
since the last two digits determine $\sigma(a)$ in this case.
When $|\sigma(a)|\geq3$, each possible value of $\sigma(a)$ determines
the last two digits. The prefixes of length three or four give two
further possibilities for $\mathcal F_1$ ($313$ and $3131$) and four
for $\mathcal F_2$ ($313$, $3131$, $131$ and $1313$).
Taking $a$ to be the two-digit word or the prefix in question and
optionally prepending $2$ realizes both parities in each case.
Thus we obtain $2(9+2)=22$ keys for $\mathcal F_1$ and
$2(9+4)=26$ for $\mathcal F_2$.

Put $I=[1/4,4/5]$ and $R(w)=F_{w^t}(I)$ for each word $w$ over
$\{1,2,3\}$. Since $F_d(I)\subseteq I$ for every $d\in\{1,2,3\}$,
we have $R(dw)=F_{w^t}(F_d(I))\subseteq R(w)$. Thus
$R(w)\subseteq R(w')$ whenever $w'$ is a suffix of $w$.

The last two digits of $a$ appear in reverse order at the start of
$[0;a^t]=r_a$. We retain them even when $|\sigma(a)|<2$
to narrow the range of $r_a$ in the endpoint comparisons.
Let $w$ be the suffix of $a$ of length $\max\{2,|\sigma(a)|\}$.
For each such key $\kappa(a)$, we define the corresponding
\emph{ordinary state} $s=(\kappa(a),R_s,\xi)$ by
\begin{equation}\label{eq:ordinary-state}
  R_s=R(w),\qquad F_a(\xi)=\min K(a).
\end{equation}
By Section~\ref{sec:state-transitions}, $\xi$ depends only on $\kappa(a)$.
Let $\mathcal S$ denote the set of ordinary states so obtained.
The word $a$ used to define $s$ need not itself satisfy $r_a\in R_s$.
We shall see an example in Section~\ref{sec:computational-verification}.

For every $s\in\mathcal S$ and every legal extension $u$ from $s$,
there is a unique $s'\in\mathcal S$ such that
$s\xrightarrow{u}s'$.

Indeed, let $a$ be a word used to construct $s$. The only possible
destination is the unique state $s'\in\mathcal S$ with key $\kappa(au)$.
Let $w$ and $w'$ be the suffixes retained for $a$ and $au$, respectively.
Since $\sigma(au)$ is a suffix of $\sigma(a)u$ and $|w|\geq2$,
$w'$ is a suffix of $wu$. Hence
\[
  F_{u^t}(R_s)=R(wu)\subseteq R(w')=R_{s'}.
\]

For the derivative ratio we use a family $\mathcal V$ of intervals
$[\rho^i,\rho^{i+1}]$
of constant relative width, with $\rho=51/50$. We take
$-155\leq i\leq154$ for $\mathcal F_1$ and $-140\leq i\leq140$
for $\mathcal F_2$. Both tables use the relative intervals
\[
  \mathcal P=\{[0,1]\}\cup
  \bigl\{[j/32,(j+2)/32]:0\leq j\leq30\bigr\}.
\]
Consecutive intervals of length $2/32$ overlap by $1/32$.
By merging them we can form any $[j/32,k/32]$
with integers $0\leq j<k\leq32$ and $k-j\geq2$. We start with
all rows in $G_0=\mathcal S^2\times\mathcal V\times\mathcal P$.

\enlargethispage{.5\baselineskip}
For both tables we use all pairs of words $(u,v)$ over $\{1,2,3\}$
with $1\leq |u|+|v|\leq3$. For a total length $k$, there are $k+1$
ways to divide the $k$ digits between the two words, including the
two cases in which one word is empty. This gives
\[
  \sum_{k=1}^3 (k+1)3^k=6+27+108=141
\]
pairs before we discard those for which $au$ or $bv$ is illegal.

Table~\ref{tab:ordinary-tables} gives the number of candidate rows
$|\mathcal S|^2|\mathcal V||\mathcal P|$ and the number of adopted
rows. For each of the two resulting tables, we verified that every
adopted row passes the covering criterion with respect to that table.
Thus both ordinary tables are closed.

\begin{table}[H]
\centering\small
\caption{Candidate and adopted rows in the ordinary tables.}
\label{tab:ordinary-tables}
\begin{tabular}{@{}crrrrr@{}}
\toprule
$\mathcal F$ & $|\mathcal S|$ & $|\mathcal V|$ & $|\mathcal P|$
  & Candidates & Adopted \\
\midrule
$\mathcal F_1$ & 22 & 310 & 32 & $4\,801\,280$ & $3\,437\,696$ \\
$\mathcal F_2$ & 26 & 281 & 32 & $6\,078\,592$ & $4\,247\,932$ \\
\bottomrule
\end{tabular}
\end{table}

\begin{remark}
We repeated the search with $I=[0,1]$ in place of $[1/4,4/5]$,
keeping all other parameters fixed. The search deleted all candidate
rows after $85$ rounds for $\mathcal F_1$ and $44$ rounds for
$\mathcal F_2$.
\end{remark}

\subsection{Additional rows for Freiman's constant}\label{sec:freiman-rows}

To make $J_{0,1/8}(32113,4322)$ in the first row of
Table~\ref{tab:hall-ray} admissible, we refine the ordinary table
for $\mathcal F_1$ and add five rows.
Put
\[
  A=32113,\qquad B=4322,\qquad u=131213,\qquad v=313121,
\]
and write $A_i=Au^i$ and $B_i=Bv^i$ for $i\geq0$.
We use the reference points
\[
  x=[0;\overline{u}],\qquad y=[0;\overline{v}],\qquad
  \zeta=[0;\overline{3}]=(\sqrt{13}-3)/2.
\]
Appending $(u,v)$ preserves the minimizing continuations of
Section~\ref{sec:hall-ray}. Thus for every $i\geq0$ we have
\[
  4+\min K(A_i)+\min K(B_i)
  =4+F_{A_i}(x)+F_{B_i}(y)=c_{\mathrm F}.
\]

Table~\ref{tab:freiman-rows} gives the five rows
$g_i=(s_i,t_i,V_i,[\alpha_i,\beta_i])$, where
$\kappa_L=(3,1,33)$ and $\kappa_R=(3,0,33)$.
Table~\ref{tab:freiman-bounds} gives the interval endpoints as exact
terminating decimals. The first three rows account for the periodic
tails that give $c_{\mathrm F}$. The last two account for tails that
are eventually constant with digit $3$.

\begin{table}[H]
\centering\small
\caption{Additional rows for Freiman's constant.}
\label{tab:freiman-rows}
\begin{tabular*}{\linewidth}{@{\extracolsep{\fill}}ccccc@{}}
\toprule
Row & $s_i$ & $t_i$ & $V_i$ & $[\alpha_i,\beta_i]$ \\
\midrule
$g_0$ & $(\kappa(A_0),\{r_{A_0}\},x)$ & $(\kappa(B_0),\{r_{B_0}\},y)$ & $V$ & $[0,1/8]$ \\
$g_1$ & $(\kappa(A_1),\{r_{A_1}\},x)$ & $(\kappa(B_1),\{r_{B_1}\},y)$ & $V$ & $[0,1/8]$ \\
$g_2$ & $(\kappa(A_2),R_2,x)$ & $(\kappa(B_2),R'_2,y)$ & $V$ & $[0,1/8]$ \\
\addlinespace
$g_3$ & $(\kappa_L,R_\zeta,\zeta)$ & $(\kappa_R,R_\zeta,\zeta)$ & $V_3$ & $[21/128,23/128]$ \\
$g_4$ & $(\kappa_L,R_\zeta,\zeta)$ & $(\kappa_R,R_\zeta,\zeta)$ & $V_4$ & $[21/128,23/128]$ \\
\bottomrule
\end{tabular*}
\end{table}

\begin{table}[H]
\centering\small
\caption{Exact bounds for the additional rows.}
\label{tab:freiman-bounds}
\vspace{.4em}
\begin{tabular}{@{}cc@{\qquad}cc@{}}
\toprule
\multicolumn{2}{c}{State intervals} &
\multicolumn{2}{c}{Derivative ratio intervals} \\
\cmidrule(r){1-2}\cmidrule(l){3-4}
$R_2$ & $[0.267649,0.267650]$ & $V$ & $[0.84563017,0.84563018]$ \\
$R'_2$ & $[0.736230,0.736231]$ & $V_3$ & $[8.43192,8.43193]$ \\
$R_\zeta$ & $[0.30277,0.30281]$ & $V_4$ & $[8.42597,8.42598]$ \\
\bottomrule
\end{tabular}
\end{table}

We choose $V$ to contain $S_{x,y}(A,B)$. Thus $g_0$ makes
$J_{0,1/8}(A,B)$ admissible. For the enlarged table to be closed,
we must cover this T-interval by finitely many admissible successors.
The same requirement applies to every T-interval represented by
each new row.

We write $g_i\xrightarrow{(p,q)}g_j$ if appending $(p,q)$ to the
words represented by $g_i$ gives a successor represented by $g_j$.
To cover the left endpoint $c_{\mathrm F}-4$, we introduce $g_1$
and $g_2$ and repeatedly append $(u,v)$, obtaining
\[
  g_0\xrightarrow{(u,v)}g_1\xrightarrow{(u,v)}g_2
  \xrightarrow{(u,v)}g_2\xrightarrow{(u,v)}g_2
  \xrightarrow{(u,v)}\cdots.
\]
The words $u$ and $v$ are cyclic shifts of each other. Indeed, with
$w=13121$ we have $u=w3$ and $v=3w$, so $x=F_w(y)$ and $y=F_3(x)$.
The chain rule gives
\[
  \begin{aligned}
    F_u'(x)&=(F_w\circ F_3)'(x)=F_w'(y)F_3'(x),\\
    F_v'(y)&=(F_3\circ F_w)'(y)=F_3'(x)F_w'(y).
  \end{aligned}
\]
Thus $F_u'(x)=F_v'(y)$. Since $F_u(x)=x$ and $F_v(y)=y$, we have
\[
  d_{u,x,x}(r)=|F_u'(x)|=|F_v'(y)|=d_{v,y,y}(s)
  \qquad (r,s\in[0,1]).
\]
Hence $V'=V$ for all three transitions, including the transition
from $g_2$ to itself. In particular, iterating \eqref{eq:ratio-transition}
gives
\[
  S_{x,y}(A_i,B_i)=S_{x,y}(A,B)
  \qquad (i\geq0).
\]

For $i=0,1$, the row $g_i$ represents only $J_{0,1/8}(A_i,B_i)$.
Indeed, $r_a=[0;a^t]$ and the parity of $|a|$ recorded in $\kappa(a)$
determine $a$ uniquely, since the two finite continued fraction
expansions of $r_a$ have lengths of opposite parity.

We choose $g_2$ so that it represents $J_{0,1/8}(A_i,B_i)$ for
every $i\geq2$.
For $i\geq1$, the keys $\kappa(A_i)$ and $\kappa(B_i)$ remain constant,
whereas $r_{A_i}$ and $r_{B_i}$ continue to vary according to
\[
  r_{A_{i+1}}=F_{u^t}(r_{A_i}),\qquad
  r_{B_{i+1}}=F_{v^t}(r_{B_i}).
\]
We choose $R_2$ and $R'_2$ to contain the initial values and the
corresponding fixed points, so that
\[
  r_{A_2},\ [0;\overline{u^t}]\in R_2,\qquad
  r_{B_2},\ [0;\overline{v^t}]\in R'_2.
\]
By \eqref{eq:prefix-map}, both maps are increasing contractions.
For either map, the image of any point lies between that point and
the fixed point. Thus $F_{u^t}(R_2)\subseteq R_2$ and
$F_{v^t}(R'_2)\subseteq R'_2$.

The successor obtained by appending $(u,v)$ covers only part of
$J_{0,1/8}(A_i,B_i)$. For $i\geq0$, consider the point
\[
  \tau_i=[0;A_i\,1312\overline{3}]+[0;B_i\,31\overline{3}].
\]
For $i=0,1,2$, direct comparison of the endpoints gives
\[
  \tau_i\in J_{0,1/8}(A_i,B_i)
  \setminus J_{0,1/8}(A_{i+1},B_{i+1}).
\]
For each of these three values of $i$, we also checked that no
extension pair used in our search for $g_i$ yields a successor
that both contains $\tau_i$ and is represented by an ordinary row.

To cover a neighborhood of each $\tau_i$, we introduce $g_3$ and
$g_4$. Both tails in $\tau_i$ eventually consist entirely of $3$'s,
so we take $\zeta=[0;\overline{3}]$ as the reference point on both
sides. Writing $w_m=(1312\,3^m,31\,3^m)$, we use the transitions
\[
  g_0\xrightarrow{w_6}g_3,\qquad
  g_1\xrightarrow{w_4}g_4,\qquad
  g_2\xrightarrow{w_4}g_4.
\]
All three transitions give the same pair of keys $(\kappa_L,\kappa_R)$.
Writing $w_m=(p,q)$, we choose $R_\zeta$ to contain the
fixed point $\zeta$ and all six images $F_{p^t}(R_{s_i})$ and
$F_{q^t}(R_{t_i})$ for $i=0,1,2$. For each of the three transitions
above, we compute the image $V'$ of $V$ as in
Section~\ref{sec:state-transitions}.
We choose $V_3$ to contain the image from $g_0$ and $V_4$ to
contain both images from $g_1$ and $g_2$.
Thus $g_3$ and $g_4$ differ only in their derivative ratio intervals.

For both $g_3$ and $g_4$, we choose $[21/128,23/128]$ as the
relative interval. Indeed, for any pair of words $a,b$ represented
by either row, we have
\[
  0.1721<\frac{F_a(\zeta)+F_b(\zeta)-\ell(a,b)}{W(a,b)}<0.1723.
\]
To see this, put $T=F_a(\zeta)+F_b(\zeta)$ and $S=S_{\zeta,\zeta}(a,b)$.
Since both words end in $33$, with $|a|$ odd and $|b|$ even,
the alternating order of continued fractions and
\eqref{eq:normalized-difference} give
\[
  \begin{aligned}
    \frac{T-\ell(a,b)}{h(a,b)-T}
    &=\frac{F_a(\zeta)-F_a(x)+F_b(\zeta)-F_b(y)}
           {F_a(y)-F_a(\zeta)+F_b(x)-F_b(\zeta)}\\
    &=\frac{|F_a'(\zeta)|P(r_a)+|F_b'(\zeta)|Q(r_b)}
           {|F_a'(\zeta)|Q(r_a)+|F_b'(\zeta)|P(r_b)}\\
    &=\frac{P(r_a)+S Q(r_b)}{Q(r_a)+S P(r_b)},
  \end{aligned}
\]
where
\[
  P(r)=(x-\zeta)\frac{1+r\zeta}{1+rx},\qquad
  Q(r)=(\zeta-y)\frac{1+r\zeta}{1+ry}.
\]
Since $P$ is decreasing and $Q$ is increasing on $R_\zeta$, we bound
the numerator and denominator separately for $r_a,r_b\in R_\zeta$
and $S\in V_3\cup V_4$. Applying the increasing function
$t\mapsto t/(1+t)$ to the bounds on this ratio gives the stated
bounds on $(T-\ell(a,b))/W(a,b)$.

For the table to be closed, we must in turn cover every T-interval
represented by $g_3$ or $g_4$. Our choice of $\zeta$ allows us to
follow the two periodic tails indefinitely via the transitions
\[
  g_3\xrightarrow{(33,33)}g_3\xrightarrow{(33,33)}\cdots,\qquad
  g_4\xrightarrow{(33,33)}g_4\xrightarrow{(33,33)}\cdots.
\]
Indeed, appending $(33,33)$ preserves the keys, and
$F_{33}(R_\zeta)\subseteq R_\zeta$ by the same contraction argument.
Since $F_{33}(\zeta)=\zeta$, the chain rule gives
\[
  S_{\zeta,\zeta}(a33,b33)=S_{\zeta,\zeta}(a,b).
\]
Moreover, appending $(33,33)$ leaves $T$ unchanged.
Since the initial extension of $(A_i,B_i)$ by $w_6$ or $w_4$ gives
$T=\tau_i$, the uniform bound places $\tau_i$ in the interior of
every T-interval obtained in this way.

In Section~\ref{sec:ordinary-tables}, we considered all $141$ pairs
of extensions $(p,q)$ satisfying $1\leq |p|+|q|\leq3$.
Here we allow longer words. For each $g_i$, we start with the
pairs of extensions described above for that row.
To complete the covering, we add finitely many other
pairs that give transitions to ordinary rows. The resulting sets
for $g_0,\ldots,g_4$ contain $69$, $56$, $56$, $18$ and $20$ pairs,
respectively.
Each pair $(p,q)$ may yield several admissible successors
$J_{\alpha',\beta'}(ap,bq)$ with different relative intervals,
as in Section~\ref{sec:covering-criterion}.

We refine the derivative ratio grid for $\mathcal F_1$ by inserting
the six endpoints of $V,V_3,V_4$, giving $310+6=316$ intervals.
The endpoints of $V$ split $[\rho^{-9},\rho^{-8}]$ into three
subintervals, and those of $V_3$ and $V_4$ split
$[\rho^{107},\rho^{108}]$ into five. In the ordinary table,
$13\,065$ adopted rows use the first interval and $9\,933$ use
the second. Copying each such row to each of its subintervals gives
\[
  3\,437\,696+2\cdot13\,065+4\cdot9\,933=3\,503\,558
\]
ordinary rows. For these rows we use only the $141$ pairs of
Section~\ref{sec:ordinary-tables} and only ordinary successors.
Adding $g_0,\ldots,g_4$ brings the total to $3\,503\,563$ rows.
We verified that every row passes the covering criterion with
respect to the enlarged table.
Thus the enlarged table is closed.

\subsection{Noncentral bounds}\label{sec:noncentral-bounds}

Let $\mathcal F$ be either $\mathcal F_1$ or $\mathcal F_2$.
We seek a bound $\Theta$ as in Lemma~\ref{lem:markov}, valid for
all completions of a fixed block $(a,b;c)$.
We first compute $B_{\mathcal F}$, the largest local
value on a legal bi-infinite sequence over $\{1,2,3\}$. For a legal
word $h$, put
\[
  E(h)=\{[0;u]:u\in\{1,2,3\}^{\mathbb N},\ hu\text{ is legal}\}.
\]
The extrema of $E(h)$ are attained by eventually periodic tails
as in Section~\ref{sec:state-transitions}. We evaluate and compare
them exactly as real algebraic numbers.

Let $w=d_{-2}d_{-1}d_0d_1d_2$ be a legal word over $\{1,2,3\}$.
Since the forbidden words are palindromes of length five, the two
tails outside $w$ can be chosen independently, using $w^t$ on the
left and $w$ on the right. Both two-digit maps are increasing, so
the largest value at the middle digit is
\[
  d_0+F_{d_{-1}d_{-2}}(\max E(w^t))
     +F_{d_1d_2}(\max E(w)).
\]
Maximizing over the $242$ legal words for $\mathcal F_1$ and the
$241$ for $\mathcal F_2$, we obtain
\[
  B_{\mathcal F_1}=\frac{4\sqrt{462}}{19},\qquad
  B_{\mathcal F_2}=\frac{4\sqrt{41667}}{181}.
\]
In both cases the maximum is attained at $21313$ and its reversal.

Write $a=a_1\cdots a_n$ and $b=b_1\cdots b_m$, where $n+m\geq1$.
In a completion
\[
  z=\ldots,u_2,u_1,
  \underbrace{a_n,\ldots,a_1,c^*,b_1,\ldots,b_m}_{\text{fixed block}},
  v_1,v_2,\ldots,
\]
we first consider a position $i\ne0$ in the fixed block. Read the
fixed digits on either side of $z_i$ outwards to obtain words $p$
on the left and $q$ on the right. The maximum of $\lambda_i(z)$
over all completions is
\[
  z_i+\max_{x\in E(a)}F_p(x)+\max_{y\in E(b)}F_q(y).
\]
By monotonicity, it suffices to check the extrema of $E(a)$ and $E(b)$.
Let $C$ be the largest of these bounds over the noncentral positions
in the fixed block.

\begin{figure}[H]
\centering
\begin{tikzpicture}[font=\normalsize,inner sep=0pt,
    reading/.style={->,>=stealth,semithick}]
  \fill[black!12] (2.52,-0.77) rectangle (3.16,0.77);
  \draw[densely dashed] (0,-0.99) -- (0,0.99);
  \node[anchor=base east] at (-0.17,0.31)
    {$z=\ldots,u_2,u_1,a_n,\ldots,a_1,c^*,b_1,\ldots,b_m$};
  \node[anchor=base east] at (-0.17,-0.50)
    {$z'=\ldots,w_4,w_3,w_2,w_1$};
  \foreach \h in {0.31,-0.50}{
    \node[anchor=base west] at (0.17,\h) {$v_1,\ldots,v_{k-1},$};
    \node[anchor=base] at (2.84,\h) {$v_k$};
    \node[anchor=base west] at (3.16,\h) {$,v_{k+1},\ldots$};
  }
  \draw[reading] (-0.17,0.87) -- (-6.30,0.87)
    node[midway,above=3pt] {$x$};
  \draw[reading] (-0.17,-0.87) -- (-3.10,-0.87)
    node[midway,below=3pt] {$y$};
  \draw[reading] (2.48,0.87) -- (0.17,0.87)
    node[midway,above=3pt] {$p$};
  \draw[reading] (2.48,-0.87) -- (0.17,-0.87)
    node[midway,below=3pt] {$p$};
\end{tikzpicture}
\caption{The two sequences agree to the right of the dashed line.
Reading left from the shaded digit gives the same word $p$ in
both rows, followed by tails of values $x$ and $y$, respectively.}
\label{fig:noncentral-tail}
\end{figure}
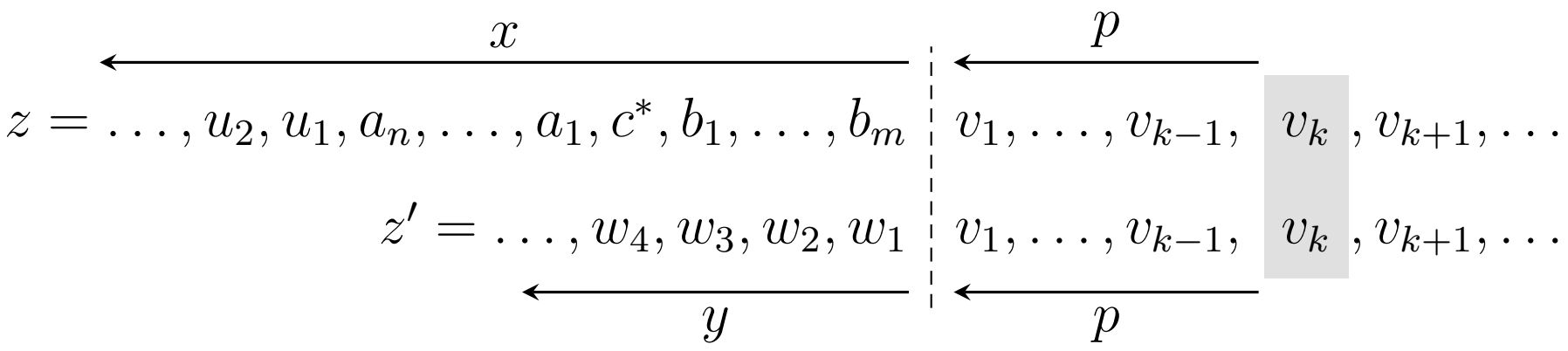

To bound the local value at a digit $v_k$ in the right tail,
we keep the entire tail $v$ and replace the digits to its left
to obtain a sequence $z'\in X_{\mathcal F}$, as in
Figure~\ref{fig:noncentral-tail}. Since $\lambda_{m+k}(z')\leq
B_{\mathcal F}$, it remains to estimate how much larger
$\lambda_{m+k}(z)$ can be.

Write $w=w_1w_2\ldots$ for the new digits read to the left from
the dashed line. The continued fractions at this boundary are
\[
  x=[0;b^t c a u]=F_{b^t c a}([0;u]),\qquad y=[0;w].
\]
Let $x_-,x_+$ be the minimum and maximum of $F_{b^t c a}$ on $E(a)$.
For $d=v_1v_2v_3v_4$, the possible values of $y$ form exactly
$E(d^t)$. Indeed, a forbidden word crossing the dashed line uses
at most four digits of $v$. Since $\mathcal F$ is closed under
reversal, $z'$ is legal if and only if $d^t w$ is legal.

Write $y_-=\min E(d^t)$ and $y_+=\max E(d^t)$. The amount by
which $[x_-,x_+]$ extends beyond $[y_-,y_+]$ on either side is
bounded by
\[
  \delta_R(d)=\max\{0,\,y_--x_-,\,x_+-y_+\}.
\]
Define $\delta_L(d)$ by interchanging $a$ and $b$, and put
\[
  \Delta=\max\left\{
    \max_{\substack{d\in\{1,2,3\}^4\\ bd\text{ legal}}}\delta_R(d),
    \max_{\substack{d\in\{1,2,3\}^4\\ ad\text{ legal}}}\delta_L(d)
  \right\}.
\]

\begin{lemma}\label{lem:noncentral-bound}
For every completion $z$ of $(a,b;c)$, we have
\[
  \lambda_i(z)\leq B_{\mathcal F}+\Delta
  \qquad\text{if } i<-n \text{ or } i>m.
\]
Consequently, in Lemma~\ref{lem:markov} we may take
\[
  \Theta=\max\{C,\,B_{\mathcal F}+\Delta\}.
\]
\end{lemma}

\begin{proof}
Fix $k\geq1$ and consider the digit $v_k$ at position $m+k$.
Reading left from $v_k$ in Figure~\ref{fig:noncentral-tail}, we
first read $p=v_{k-1}\cdots v_1$, with $p=\varepsilon$ for $k=1$.
Since $v_k$ and all digits to its right are unchanged,
\[
  \lambda_{m+k}(z)-\lambda_{m+k}(z')=F_p(x)-F_p(y).
\]
We may choose $w$ separately for each $k$. If $F_p$ is increasing,
take $y=y_+$, so $x-y\leq\delta_R(d)$. Otherwise take $y=y_-$,
so $y-x\leq\delta_R(d)$. In either case, monotonicity and
\eqref{eq:tail-bound} give $F_p(x)-F_p(y)\leq\delta_R(d)$.
Thus
\[
  \lambda_{m+k}(z)\leq\lambda_{m+k}(z')+\delta_R(d)
  \leq B_{\mathcal F}+\Delta.
\]
The same argument with $a$ and $b$ interchanged applies to the
left tail. The second assertion follows from the definition of $C$.
\end{proof}

\subsection{Verification of the initial intervals}
\label{sec:computational-verification}

\begin{proof}[Proof of Propositions~\ref{prop:hall-ray} and~\ref{prop:below-ray}]
Fix a row $j$ of Table~\ref{tab:hall-ray} or~\ref{tab:below-ray}
and write $J=J_{p/32,q/32}(a,b)$. To prove $J\subseteq K(a)+K(b)$,
we use the enlarged closed table of Section~\ref{sec:freiman-rows}
for Table~\ref{tab:hall-ray} and the ordinary closed tables of
Section~\ref{sec:ordinary-tables} for Table~\ref{tab:below-ray}.

For rows $1$--$4$, $6$, $12$--$14$, $16$--$29$ and $51$--$54$ of
Table~\ref{tab:hall-ray} and all rows of Table~\ref{tab:below-ray},
we verified that $J$ is a union of admissible T-intervals with the
same words $a,b$. Thus Lemma~\ref{lem:successive-coverings} gives
\[
  J=\bigcup_{i=1}^n J_{\alpha_i,\beta_i}(a,b)
    \subseteq K(a)+K(b).
\]
In particular, for row $1$ of Table~\ref{tab:hall-ray} we have
$n=1$, since $g_0$ makes $J_{0,1/8}(32113,4322)$ admissible.

To verify the union above, we check that the adopted rows
$(s,t,V,[\alpha_i,\beta_i])$ satisfy
\[
  (a,\xi)\in s,\qquad (b,\eta)\in t,\qquad S_{\xi,\eta}(a,b)\in V,
  \qquad \bigcup_{i=1}^n[\alpha_i,\beta_i]=[p/32,q/32].
\]
For the state memberships we check both the keys and the conditions
$r_a=[0;a^t]\in R_s$ and $r_b=[0;b^t]\in R_t$.

For rows $5$, $7$--$11$, $15$ and $30$--$50$ of Table~\ref{tab:hall-ray},
there is a word $w\in\{a,b\}$ such that $r_w\notin R_s$ for
every state $s$ in the enlarged table with key $\kappa(w)$.
Thus no T-interval with these words $a,b$ is admissible.
By exact endpoint comparisons we verified that $J$ is covered by
successors $J_i=J_{\alpha_i,\beta_i}(au_i,bv_i)$, allowing
$|u_i|+|v_i|>3$. Each $J_i$ is a union of admissible T-intervals
with words $au_i,bv_i$, by the same checks as above.
Hence Lemma~\ref{lem:successive-coverings} gives
\[
  J\subseteq\bigcup_{i=1}^n J_i
   \subseteq\bigcup_{i=1}^n\bigl(K(au_i)+K(bv_i)\bigr)
   \subseteq K(a)+K(b).
\]
Appendix~\ref{app:reproducibility} specifies where the finite
covers are recorded.

For example, row $5$ of Table~\ref{tab:hall-ray} gives
$J=J_{3/32,28/32}(313,313)$. The ordinary state with key
$\kappa(313)$ cannot be used directly, since
\[
  r_{313}=\frac{4}{15}\notin R(313)
  =F_{313}([1/4,4/5])=[24/91,17/64].
\]
In this case, we use seven successors to cover $J$.

Section~\ref{sec:noncentral-bounds} gives the stated values of
$B_{\mathcal F_1}$ and $B_{\mathcal F_2}$, with
$B_{\mathcal F_1}<c_{\mathrm F}$. For each row, we applied
Lemma~\ref{lem:noncentral-bound} to $(a,b;c)$ or to a shorter
pair of prefixes with the same central digit, as explained after
Lemma~\ref{lem:markov}. In every case we verified that
$B_{\mathcal F}\leq\Theta\leq L_j$. Hence
every completion $z$ of $(a,b;c)$ satisfies
$\lambda_i(z)\leq L_j$ for all $i\ne0$.

Finally, for each row we verified by exact comparison that
\[
  c+\ell(a,b)+\frac{p}{32}W(a,b)
  \leq L_j<U_j\leq
  c+\ell(a,b)+\frac{q}{32}W(a,b).
\]
Thus $[L_j,U_j]\subseteq c+J$, as required.
\end{proof}

\section{Further questions}\label{sec:further-questions}

Berstein conjectured that $[4.1,4.52]\subseteq L$
(see \cite[Section~1.2]{EMM}). Theorem~\ref{thm:below} gives
$I_2=[4.51104888,4.52]$ at the right end of this interval.
It covers about $2.1\%$ of the conjectured interval by length.
How far to the left can we extend $I_2$?

The method developed in this paper appears to reach much further
than we initially anticipated. It also seems particularly well
suited to autonomous research by AI agents.

The GitHub repository \texttt{K-Yamada-2002/Berstein}~\cite{BersteinProject}
documents a separate research project in which AI agents
(ChatGPT Dots and Astra 6.3 at the time of writing)
have been investigating Berstein's conjecture autonomously, taking
our method as their starting point.
To overcome technical difficulties in extending the interval to the
left, the agents modified the method itself. For example, they
replaced the derivative ratio by the ratio of the widths of the
two cylinders.

\begin{samepage}
The project reports the inclusion
\[
  [4.311899782449943136,\,4.52]\subseteq L\cap M,
\]
which covers nearly half ($49.5\%$) of the conjectured interval
by length. The project also reports that the connected components
of $L$ and $M$ containing $4.52$ have the same right endpoint,
$4.520794225892\ldots$. The author has not yet independently
verified these results.
\par
\end{samepage}

The fact that variations of the same method yield intervals in
different regions of the spectra raises a more fundamental question.
Is there a common mechanism that gives rise to all intervals in the
two spectra, including Hall's ray?

The method developed in this paper may have captured only a small
part of such a mechanism. The role of forbidden words in our
construction suggests that they constitute one of its ingredients.
The complexity of our proof, particularly the additional construction
near Freiman's constant in Section~\ref{sec:freiman-rows}, may itself
reflect our incomplete understanding of the underlying structure.

We are still at an early stage in the study of the interiors of the
Lagrange and Markov spectra, particularly below Hall's ray. We hope
that a deeper understanding of the underlying mechanism will lead to
more general results, simpler proofs, and ultimately a complete
description of the interiors of both spectra.

\appendix

\clearpage
\section{Initial intervals for Hall's ray}\label{app:hall-ray}

\begingroup
\linespread{1}\small
IDs start at $1$ in \texttt{certificates/ray.json}. The relative interval
is $[p/32,q/32]$. After imposing the noncentral bound, we round the
endpoints inwards to nine decimal places, keeping $c_{\mathrm F}$ exact.

\setlength{\intextsep}{4pt plus 6pt minus 3pt}
\begin{table}[H]
\caption{Initial intervals for Proposition~\ref{prop:hall-ray}
with $\mathcal F_1=\{31313\}$.}\label{tab:hall-ray}
\centering
\linespread{1}\fontsize{9}{9.25}\selectfont
\setlength{\tabcolsep}{3pt}
\begin{tabular*}{\linewidth}{@{\extracolsep{\fill}}rr rr r rr rr@{}}
\toprule
$j$ & ID & $a$ & $b$ & $c$ & $p$ & $q$ & $L_j$ & $U_j$ \\
\midrule
1 & 1 & 32113 & 4322 & 4 & 0 & 4 & $c_{\mathrm F}$ & 4.527851451 \\
2 & 2 & 4322 & 32113 & 4 & 2 & 31 & 4.527840509 & 4.527999176 \\
3 & 3 & 4323 & 32113 & 4 & 2 & 31 & 4.527950052 & 4.528081536 \\
4 & 4 & 4322 & 32112 & 4 & 2 & 31 & 4.528078987 & 4.528311563 \\
5 & 5 & 313 & 313 & 4 & 3 & 28 & 4.528170398 & 4.530731725 \\
\addlinespace[1.8pt]
6 & 6 & 321 & 431 & 4 & 1 & 31 & 4.528615391 & 4.532178825 \\
7 & 7 & 31 & 31 & 4 & 4 & 26 & 4.532138616 & 4.555654286 \\
8 & 8 & 31 & 32 & 4 & 1 & 31 & 4.555244847 & 4.578046049 \\
9 & 9 & 33 & 311 & 4 & 2 & 31 & 4.577688789 & 4.587088669 \\
10 & 10 & 32 & 32 & 4 & 4 & 30 & 4.582911318 & 4.594642155 \\
\addlinespace[1.8pt]
11 & 11 & 32 & 33 & 4 & 0 & 31 & 4.592998956 & 4.603802731 \\
12 & 12 & 212 & 431 & 4 & 18 & 31 & 4.602833679 & 4.605562877 \\
13 & 14 & 431 & 21231 & 4 & 16 & 31 & 4.605194377 & 4.605736663 \\
14 & 15 & 332 & 333 & 4 & 1 & 31 & 4.605712723 & 4.606674104 \\
15 & 16 & 33 & 33 & 4 & 4 & 30 & 4.605874665 & 4.612266290 \\
\addlinespace[1.8pt]
16 & 17 & 331 & 331 & 4 & 2 & 28 & 4.609763593 & 4.612358705 \\
17 & 18 & 431 & 2111 & 4 & 1 & 14 & 4.612305571 & 4.614608518 \\
18 & 20 & 432 & 2111 & 4 & 19 & 24 & 4.614260675 & 4.615061201 \\
19 & 23 & 431 & 21111 & 4 & 0 & 31 & 4.615055251 & 4.617711528 \\
20 & 26 & 43131 & 211113 & 4 & 17 & 29 & 4.617697165 & 4.617777204 \\
\addlinespace[1.8pt]
21 & 27 & 211321 & 421133 & 4 & 27 & 31 & 4.617772054 & 4.617783106 \\
22 & 28 & 21132 & 42112 & 4 & 0 & 31 & 4.617778205 & 4.618089603 \\
23 & 29 & 2113 & 42111 & 4 & 1 & 13 & 4.617834329 & 4.618391098 \\
24 & 30 & 433 & 2112 & 4 & 1 & 4 & 4.618321335 & 4.618544816 \\
25 & 31 & 2113 & 4212 & 4 & 1 & 15 & 4.618463657 & 4.619137898 \\
\addlinespace[1.8pt]
26 & 32 & 421 & 2113 & 4 & 0 & 31 & 4.618694727 & 4.620242847 \\
27 & 33 & 211 & 431 & 4 & 19 & 24 & 4.620015168 & 4.622090626 \\
28 & 34 & 433 & 2113 & 4 & 0 & 13 & 4.621861505 & 4.622450753 \\
29 & 35 & 432 & 2113 & 4 & 1 & 30 & 4.622377462 & 4.623854339 \\
30 & 36 & 21 & 31 & 4 & 1 & 31 & 4.623756324 & 4.670366183 \\
\addlinespace[1.8pt]
31 & 37 & 32 & 211 & 4 & 2 & 31 & 4.670316085 & 4.688046876 \\
32 & 38 & 22 & 311 & 4 & 0 & 29 & 4.684143987 & 4.703111155 \\
33 & 39 & 23 & 31 & 4 & 1 & 31 & 4.698300098 & 4.721954809 \\
34 & 40 & 33 & 221 & 4 & 0 & 31 & 4.720700656 & 4.730114747 \\
35 & 41 & 21 & 21 & 4 & 4 & 26 & 4.724696004 & 4.769541459 \\
\addlinespace[1.8pt]
36 & 42 & 21 & 22 & 4 & 0 & 31 & 4.767820276 & 4.813453432 \\
37 & 43 & 23 & 211 & 4 & 2 & 31 & 4.813399787 & 4.831955636 \\
38 & 44 & 11 & 31 & 4 & 0 & 15 & 4.822222046 & 4.869350469 \\
39 & 45 & 32 & 112 & 4 & 3 & 31 & 4.868549083 & 4.887544714 \\
40 & 46 & 31 & 111 & 4 & 2 & 31 & 4.876152824 & 4.921209021 \\
\addlinespace[1.8pt]
41 & 47 & 11 & 21 & 4 & 0 & 31 & 4.916561669 & 5.028988214 \\
42 & 48 & 22 & 111 & 4 & 3 & 31 & 5.023079227 & 5.064296271 \\
43 & 49 & 12 & 21 & 4 & 4 & 30 & 5.061295151 & 5.122414554 \\
44 & 50 & 12 & 22 & 4 & 1 & 31 & 5.104954511 & 5.158485124 \\
45 & 51 & 11 & 11 & 4 & 4 & 26 & 5.137440636 & 5.252168341 \\
\addlinespace[1.8pt]
46 & 52 & 11 & 12 & 4 & 0 & 31 & 5.251911550 & 5.374019906 \\
47 & 53 & 11 & 13 & 4 & 1 & 29 & 5.327175990 & 5.422678546 \\
48 & 54 & 12 & 12 & 4 & 4 & 30 & 5.397894298 & 5.467133929 \\
49 & 55 & 12 & 13 & 4 & 0 & 18 & 5.459095681 & 5.497523684 \\
50 & 56 & 13 & 121 & 4 & 1 & 30 & 5.485783685 & 5.524726426 \\
\midrule
51 & 57 & 321 & 421 & 5 & 0 & 31 & 5.522652641 & 5.527078281 \\
52 & 58 & 322 & 431 & 5 & 2 & 28 & 5.525777279 & 5.527546990 \\
53 & 59 & 321 & 433 & 5 & 0 & 6 & 5.527121828 & 5.527698648 \\
54 & 60 & 321 & 432 & 5 & 0 & 13 & 5.527586859 & 5.528909437 \\
\bottomrule
\end{tabular*}
\end{table}
\endgroup

\clearpage
\section{Initial intervals below Hall's ray}\label{app:below-ray}

\begingroup
\linespread{1}\small
The IDs refer to entries in \texttt{certificates/roots.json}, numbered
from $1$ in each list. Rows $1$--$14$ use the \texttt{original} list
for $\mathcal F_1=\{31313\}$, and rows $15$--$24$ use the \texttt{table}
list for $\mathcal F_2=\{31313,13131\}$. The relative interval is
$[p/32,q/32]$.

After imposing the noncentral bound, we round the endpoints inwards
to twelve decimal places.

\begin{table}[H]
\caption{Initial intervals for Proposition~\ref{prop:below-ray}.}
\label{tab:below-ray}
\centering
\linespread{1}\fontsize{9}{12}\selectfont
\setlength{\tabcolsep}{2pt}
\begin{tabular*}{\linewidth}{@{\extracolsep{\fill}}rr rr r rr rr@{}}
\toprule
$j$ & ID & $a$ & $b$ & $c$ & $p$ & $q$ & $L_j$ & $U_j$ \\
\midrule
1 & 1 & 323 & 431 & 4 & 2 & 29 & 4.525091633728 & 4.525614219680 \\
2 & 2 & 32333 & 431331 & 4 & 2 & 31 & 4.525614193148 & 4.525622703876 \\
3 & 3 & 323213 & 4313121 & 4 & 1 & 30 & 4.525621402492 & 4.525628376637 \\
4 & 4 & 3233 & 4313 & 4 & 3 & 28 & 4.525627944386 & 4.525747429258 \\
5 & 5 & 322 & 4311 & 4 & 2 & 31 & 4.525740713226 & 4.527184427172 \\
\addlinespace[2pt]
6 & 6 & 322 & 431 & 4 & 2 & 28 & 4.525777278416 & 4.527546990114 \\
7 & 7 & 32231 & 43121 & 4 & 2 & 29 & 4.527506149077 & 4.527604057467 \\
8 & 8 & 32231213 & 4312131 & 4 & 27 & 31 & 4.527603974652 & 4.527604382331 \\
9 & 9 & 322313 & 431213 & 4 & 3 & 30 & 4.527604334807 & 4.527614205048 \\
10 & 10 & 32233 & 43133 & 4 & 2 & 28 & 4.527612718641 & 4.527628726865 \\
\addlinespace[2pt]
11 & 11 & 3223331 & 4313321 & 4 & 2 & 29 & 4.527628450729 & 4.527629295157 \\
12 & 12 & 322333133 & 431332133 & 4 & 2 & 29 & 4.527629289219 & 4.527629297174 \\
13 & 13 & 3223331213 & 4313321313 & 4 & 4 & 30 & 4.527629296934 & 4.527629301379 \\
14 & 14 & 32233313 & 43133213 & 4 & 3 & 30 & 4.527629298038 & 4.527629382710 \\
\midrule
15 & 1 & 1213213 & 1312313 & 3 & 2 & 29 & 4.521733145793 & 4.521749187292 \\
16 & 2 & 12132 & 13123 & 3 & 1 & 31 & 4.521746986561 & 4.522197857403 \\
17 & 3 & 1213 & 13122 & 3 & 1 & 14 & 4.521829510547 & 4.522676080222 \\
18 & 4 & 1213 & 131211 & 3 & 1 & 14 & 4.522583024490 & 4.523414213643 \\
19 & 5 & 12131 & 13122 & 3 & 1 & 29 & 4.522860742191 & 4.523752687998 \\
20 & 6 & 12131 & 131211 & 3 & 3 & 26 & 4.523675600315 & 4.524381058392 \\
21 & 7 & 3231 & 431 & 4 & 2 & 31 & 4.524218528701 & 4.525320239575 \\
\midrule
22 & 8 & 1212 & 1311 & 3 & 4 & 30 & 4.511048877943 & 4.516468406695 \\
23 & 9 & 1213 & 1311 & 3 & 1 & 27 & 4.515235708208 & 4.519857917686 \\
24 & 10 & 12131 & 131112 & 3 & 3 & 27 & 4.519543072596 & 4.520265261347 \\
\bottomrule
\end{tabular*}
\end{table}
\endgroup

\clearpage
\section{Implementation details}\label{app:implementation}

\begingroup
\linespread{1.06}\selectfont
\subsection{Exact arithmetic}

SageMath evaluates the eventually periodic tails of
Section~\ref{sec:state-transitions} as real algebraic numbers.
Before rounding, we identify equal tails to combine their coefficients
in Section~\ref{sec:comparison}. We also detect equal constant
derivative factors in \eqref{eq:ratio-transition} and use $V'=V$
in that case.

In Section~\ref{sec:computational-verification} we use exact rational
and algebraic arithmetic to check the finite covers and compute
$(c+J)\cap[\Theta,\infty)$ with $\Theta$ as in Lemma~\ref{lem:noncentral-bound}.
Rounding these intervals inwards to nine decimal places in
Table~\ref{tab:hall-ray} and twelve in Table~\ref{tab:below-ray},
while keeping $c_{\mathrm F}$ exact, preserves the required coverage.

\subsection{Interval arithmetic}

The C++ program uses $D=2^{48}$ for the ordinary tables and $D=2^{56}$
for the enlarged table. It rounds $[l,h]$ outwards to
$[\lfloor Dl\rfloor/D,\lceil Dh\rceil/D]$. Products and quotients
use all four endpoint pairs, with division restricted to positive
divisor intervals.

Consider the first term on the right of \eqref{eq:endpoint-comparison}.
As in Section~\ref{sec:comparison}, write
\[
  \frac{A_u(\gamma)-A_{u'}(\gamma')}{|F_a'(\xi)|}
  =\sum_i c_i X_i,\qquad
  X_i=\frac{F_a(z_i)-F_a(w_i)}{|F_a'(\xi)|}.
\]
The relative endpoints are multiples of $1/D$, so $c_i=m_i/D$
for nonnegative integers $m_i$. If $X_i\in[l_i/D,h_i/D]$, then
\[
  \sum_i c_i X_i\in
  \left[\frac{\sum_i m_i l_i}{D^2},\,
        \frac{\sum_i m_i h_i}{D^2}\right].
\]
We round only after summing the numerators, and proceed likewise for $B_v$.

The positive coefficients initially sum to $(1-\gamma)+\gamma=1$.
Cancellation between terms with the same tail can reduce this sum.
Hence $\sum_i m_i=D\sum_i c_i\leq D$.
Since $l_i,h_i$ are signed $64$-bit integers and $D\leq2^{56}$,
\[
  \left|\sum_i m_i l_i\right|
  \leq\sum_i m_i|l_i|\leq 2^{63}D\leq 2^{119}.
\]
The same bound holds for the upper endpoint. Thus both sums fit in
signed $128$-bit integers. The program stops if a rounded numerator
does not fit in $64$ bits.

Write $t_0<\cdots<t_N$ for the powers of $\rho=51/50$ used in
Section~\ref{sec:ordinary-tables}, inserting the six endpoints of
$V,V_3,V_4$ for the enlarged table of Section~\ref{sec:freiman-rows}.
Put $\widehat V_k=[t_k,t_{k+1}]$. If the two derivative factors in
\eqref{eq:ratio-transition} are equal constants, we keep the parent
interval $V'=V$ and skip the rounding test below. Otherwise, given
an enclosure $V'\subseteq[l,h]$, we certify
\[
  V'\subseteq\bigcup_{k=i}^{j-1}\widehat V_k=[t_i,t_j]
  \qquad\text{if}\qquad
  t_i\leq\frac{\lceil Dt_i\rceil}{D}
  \leq l\leq h
  \leq\frac{\lfloor Dt_j\rfloor}{D}\leq t_j.
\]
We discard the transition pair if $[t_0,t_N]$ fails this test or if the
rounded lower bound for $d_{u,\xi,\xi'}(r_a)$ is zero.
For every retained transition pair, each proposed relative interval
requires an adopted row for every grid interval $\widehat V_k$ used
to cover $V'$.

We require a nonnegative lower bound for the difference in
\eqref{eq:endpoint-comparison}. Insufficient precision can prevent
certification but cannot produce a false covering.\par
\endgroup

\clearpage
\section{Reproducibility}\label{app:reproducibility}

\begingroup
\linespread{1}\selectfont
\subsection{Verification procedure}\label{app:verification-procedure}

For code and certificates, see commit
\href{https://github.com/K-Yamada-2002/verify-freiman-constant/tree/2dc3054bb407362ef15d5402bb9f9f958645a1ae}{\texttt{2dc3054bb407}} of\\
\url{https://github.com/K-Yamada-2002/verify-freiman-constant}.
Use SageMath and a C++17 compiler supporting signed $128$-bit integers.
From the repository root, run
\begin{center}
  \texttt{sage -python -B verify.py}
\end{center}
If \texttt{-python} is unsupported, run \texttt{python3 -B verify.py} where \texttt{sage.all} is importable.

For each table, the program regenerates the input and metadata,
compares them with the saved files and verifies closure by checking
every adopted row against the fixed table (Section~\ref{sec:search-verification}).

It then checks the finite covers and noncentral bounds
(Section~\ref{sec:computational-verification}), verifies that each retained
interval lies in $[B_{\mathcal F},\infty)$ for its $\mathcal F$, and checks
that their union covers the stated targets. On success it exits with
status zero and prints a JSON report with the top-level field \verb|"passed": true|.

One complete run took approximately $134$ seconds on an Apple M3
running macOS 27.0 with SageMath 10.2 and Apple Clang 17.0.0.

\subsection{Certificates}

For each table, \path{certificates/} contains the numerical input
(\path{.dat}), the parameters used to generate it (\path{.meta.json})
and a record of which rows were adopted (\path{.alive.bin}).

\begin{center}
\small
\begin{tabular}{@{}ll@{}}
\toprule
File & Contents \\
\midrule
\path{original.*} & Ordinary table for $\mathcal F_1$ \\
\path{table.*} & Ordinary table for $\mathcal F_2$ \\
\path{endpoint.*} & Enlarged table for Freiman's constant \\
\path{freiman_endpoint.json} & The five additional rows $g_0,\ldots,g_4$ and their extensions \\
\path{ray.json} & Initial intervals for Hall's ray and their finite covers \\
\path{roots.json} & The $24$ initial intervals in Appendix~\ref{app:below-ray} \\
\bottomrule
\end{tabular}
\end{center}

For each additional row, \texttt{successors} in
\path{freiman_endpoint.json} lists the extension pairs and target
states. The verifier reads these lists from \path{endpoint.meta.json}
and obtains the relative intervals from the adopted rows.
Although $g_3$ and $g_4$ share the same pair of states, the program
uses separate state IDs for the two rows to distinguish their lists
of successors.

The list \texttt{endpoint.rows} in \path{ray.json} contains $85$
initial intervals covering $[c_{\mathrm F},6]$. The $54$ entries
identified by the IDs in Appendix~\ref{app:hall-ray} already cover
$[c_{\mathrm F},c_{\mathrm F}+1]$, which suffices for the argument
of Section~\ref{sec:hall-ray}.

For a cover with unchanged words $a,b$, \texttt{state\_pair\_id} and
\texttt{bin} identify $(s,t)$ and $V$, respectively. The field
\texttt{types} lists the indices of the adopted relative intervals
covering $[p/32,q/32]$.

When a cover by successors is needed, the field \texttt{entrance}
instead gives its zero-based index in \texttt{endpoint.entrances}.
For example, row $5$ of Table~\ref{tab:hall-ray} has \verb|"entrance": 0|,
so the first entry lists the seven successors of
Section~\ref{sec:computational-verification}. The verifier applies
the same checks to each successor and verifies that their union
covers $J_{3/32,28/32}(313,313)$.\par

\subsection{Schecker's argument}\label{app:schecker}

In our \href{https://github.com/K-Yamada-2002/verify-freiman-constant/blob/2dc3054bb407362ef15d5402bb9f9f958645a1ae/Schecker/doc/out/schecker.pdf}{reconstruction} (in Japanese),
we interchange the left and right extensions in Schecker's Lemma~2.
The \href{https://github.com/K-Yamada-2002/verify-freiman-constant/blob/2dc3054bb407362ef15d5402bb9f9f958645a1ae/Schecker/schecker_proof_2.ipynb}{accompanying notebook}
checks admissibility and connectedness numerically in all six cases
of the modified lemma. These checks are separate from the verification
in Appendix~\ref{app:verification-procedure}.\par
\endgroup


\clearpage
\begin{thebibliography}{99}
\bibitem{CF}
T.~W.~Cusick and M.~E.~Flahive,
\href{https://doi.org/10.1090/surv/030}{\emph{The Markoff and
Lagrange Spectra}}, Mathematical Surveys and Monographs, vol.~30,
American Mathematical Society, Providence, RI, 1989.

\bibitem{EJM}
H.~Erazo, L.~Jeffreys and C.~G.~Moreira,
\href{https://doi.org/10.4064/aa240821-26-5}{\emph{On the classical
Lagrange and Markov spectra: new results on the local dimension and
the geometry of the difference set}},
Acta Arith. \textbf{220} (2025), 29--100,
\href{https://arxiv.org/abs/2405.20581v2}{arXiv:2405.20581v2}.

\bibitem{EMM}
H.~Erazo, C.~Matheus and C.~G.~Moreira,
\emph{Boundary of the Lagrange and Markov spectra near Hall's ray},
preprint, 2026, \href{https://arxiv.org/abs/2611.27731v1}{arXiv:2611.27731v1}.

\bibitem{Freiman}
G.~A.~Freiman, \emph{Diophantine Approximations and the Geometry of
Numbers (Markov's Problem)} (in Russian), Kalinin State University,
Kalinin, 1975.

\bibitem{Hall}
M.~Hall, Jr.,
\href{https://doi.org/10.2307/1969389}{\emph{On the sum and product
of continued fractions}}, Ann. of Math. (2) \textbf{48} (1947), 966--993.

\bibitem{LMMR}
D.~Lima, C.~Matheus, C.~G.~Moreira and S.~Roma\~na,
\href{https://doi.org/10.1142/11965}{\emph{Classical and Dynamical
Markov and Lagrange Spectra: Dynamical, Fractal and Arithmetic Aspects}},
World Scientific, 2020.

\bibitem{MM}
C.~Matheus and C.~G.~Moreira,
\href{https://doi.org/10.4171/CMH/498}{\emph{Fractal geometry of the
complement of Lagrange spectrum in Markov spectrum}},
Comment. Math. Helv. \textbf{95} (2020), 593--633,
\href{https://arxiv.org/abs/1803.01230v2}{arXiv:1803.01230v2}.

\bibitem{MMPV}
C.~Matheus, C.~G.~Moreira, M.~Pollicott and P.~Vytnova,
\href{https://doi.org/10.1016/j.aim.2022.108693}{\emph{Hausdorff
dimension of Gauss--Cantor sets and two applications to classical
Lagrange and Markov spectra}},
Adv. Math. \textbf{409} (2022), Part B, Paper No.~108693,
\href{https://arxiv.org/abs/2106.06572v2}{arXiv:2106.06572v2}.

\bibitem{Moreira}
C.~G.~Moreira,
\href{https://doi.org/10.4007/annals.2018.188.1.3}{\emph{Geometric
properties of the Markov and Lagrange spectra}},
Ann. of Math. (2) \textbf{188} (2018), 145--170.

\bibitem{Perrine}
S.~Perrine, \emph{Approximation diophantienne (Th\'eorie de Markoff)},
doctoral thesis, Universit\'e de Metz, 1988, vol.~3, Part~IV.

\bibitem{Schecker}
H.~Schecker, \emph{\"Uber die Menge der Zahlen, die als Minima
quadratischer Formen auftreten}, J. Number Theory \textbf{9}
(1977), 121--141.

\bibitem{Zhang}
R.~Zhang, \emph{On general 2-dimensional lattice spectra: closedness,
Hall's ray, and examples}, preprint, 2024,
\href{https://arxiv.org/abs/2407.08753v1}{arXiv:2407.08753v1}.

\bibitem{Prove2Me}
Prove2Me,
\href{https://prove2.me/theorems/8e6a39ef-c3a0-4d28-9375-4a1595883166}%
{\emph{Freiman's maximal Hall ray}} (\texttt{Freiman.maximal\_hall\_ray})
and
\href{https://prove2.me/theorems/5a05e1fd-6961-40df-9cc7-e592d389b76a}%
{\emph{The exact Markov gap below Freiman's constant}}
(\texttt{Freiman.exact\_gap}), Lean~4 formalizations, 2026.

\bibitem{BersteinProject}
\emph{Berstein}, research project,
\url{https://github.com/K-Yamada-2002/Berstein}.
See the \href{https://github.com/K-Yamada-2002/Berstein/blob/bf34db7ee7ca3d090256984c4760219d291be32a/research/2026-12-20-width/README.md}{construction},
\href{https://github.com/K-Yamada-2002/Berstein/blob/bf34db7ee7ca3d090256984c4760219d291be32a/research/2026-12-20-width/span.md}{interval verification},
and \href{https://github.com/K-Yamada-2002/Berstein/blob/bf34db7ee7ca3d090256984c4760219d291be32a/research/2026-11-23-right-of-452/README.md}{determination of the right endpoint}.
\end{thebibliography}
\end{document}